\documentclass[11pt, reqno]{amsart}
\usepackage[a4paper, margin=1in]{geometry}

\usepackage[T1]{fontenc}

\usepackage{hyperref}
\usepackage{amsmath,amsthm,amssymb,mathtools}
\usepackage{bm}
\usepackage{bbm}
\usepackage{booktabs}
\usepackage{graphicx}
\usepackage[nameinlink,capitalize]{cleveref}
\hypersetup{colorlinks=true,linkcolor=blue,citecolor=blue,urlcolor=blue}
\usepackage{microtype}
\usepackage{enumitem}
\usepackage{mathdots}

\usepackage{nicematrix}

\usepackage{matlab-prettifier}
\usepackage{algorithm}
\usepackage[noend]{algpseudocode}

\usepackage{todonotes}

\usepackage[numbers]{natbib}
\usepackage{listings}

\newtheorem{theorem}{Theorem}[section]
\newtheorem{lemma}[theorem]{Lemma}

\newtheorem{corollary}[theorem]{Corollary}

\theoremstyle{definition}
\newtheorem{definition}[theorem]{Definition}

\newtheorem{problem}[theorem]{Problem}

\newtheorem{remark}[theorem]{Remark}

\numberwithin{equation}{section}

\begin{document}

\title{Ranks of Monomials and Elementary Symmetric Polynomials}

\author{Kangjin Han}
\address{
\parbox{\linewidth}{(Kangjin Han) Department of Liberal Arts and Sciences,
Daegu-Gyeongbuk Institute of Science \& Technology (DGIST),
Daegu 42988,
Republic of Korea}}
\email{kjhan@dgist.ac.kr}

\author{Jeong-Hoon Ju}
\address{
\parbox{\linewidth}{(Jeong-Hoon Ju) Department of Mathematical Sciences, University of Copenhagen, 5 Universitetsparken, 2100 Copenhagen Ø, Denmark}}
\email{jeonghoon.ju@math.ku.dk}

\author{Taehyeong Kim}
\address{
\parbox{\linewidth}{(Taehyeong Kim) Nonlinear Dynamics and Mathematical Application Center, Kyungpook National University, Daegu 41566, Republic of Korea}}
\email{thkim0519@knu.ac.kr}

\author{Yeongrak Kim}
\address{
\parbox{\linewidth}{(Yeongrak Kim) Department of Mathematics \& Institute of Mathematical Sciences, Pusan National University, 
	2 Busandaehak-ro 63beon-gil, Geumjeung-gu, 46241 Busan, Republic of Korea}}
\email{yeongrak.kim@pusan.ac.kr}

\author{Saerom Sim}
\address{
\parbox{\linewidth}{(Saerom Sim) Department of Liberal Arts and Sciences, Daegu-Gyeongbuk Institute of Science \& Technology (DGIST),
Daegu 42988,
Republic of Korea}}
\email{saeromsim@dgist.ac.kr}



\begin{abstract}
    In this paper, we study the tensor rank and cactus rank of monomials and elementary symmetric polynomials, viewing them as two natural generalizations of the permanent tensor. In particular, using the multigraded apolarity lemma, we determine the cactus rank of monomials and both the cactus rank and tensor rank of elementary symmetric polynomials, including the permanent tensor as a special case. Furthermore, our arguments also determine the Waring rank of the elementary symmetric polynomials of even degree. These results imply that the cactus version of Comon's conjecture holds for both monomials and elementary symmetric polynomials, and that Comon's conjecture holds for elementary symmetric polynomials.
\end{abstract}



\maketitle


\section{Introduction}

Let $T$ be a tensor in $V_1 \otimes \cdots \otimes V_d$, where $V_1,\ldots,V_d$ are finite-dimensional vector spaces over $\mathbb{C}$. The \emph{tensor rank} of $T$ is defined by the smallest number of decomposable tensors required to express the tensor as their sum, and we denote it by $\mathbf{R}(T)$. Such an expression is called a \emph{tensor decomposition} of $T$.

If $V_1=\cdots=V_d$ and $T$ is symmetric, i.e., invariant under the natural permutation action of the symmetric group $\mathfrak{S}_d$, then additionally the \emph{Waring rank} (or \emph{symmetric rank}) of $T$ is defined by the smallest number of symmetric decomposable tensors required to express the tensor as their sum, and we denote it by $\mathbf{R}_S(T)$. Such an expression is called a \emph{Waring decomposition} of $T$. In this case, the tensor $T$ corresponds to a homogeneous polynomial $F$ of degree $d$ by polarization and diagonalization, and the Waring rank coincides with the smallest number of linear forms required to express the polynomial as the sum of their $d$-th powers; we also denote it by $\mathbf{R}_S(F)$ and call such an expression a Waring decomposition of $F$. We refer to \cite{landsberg2012tensors} for more details.

If $d=2$, then a tensor is a matrix and a symmetric tensor is a symmetric matrix. In this case, both the tensor rank and the Waring rank coincide with the usual matrix rank. That is, they are generalizations of the rank of a matrix. However, when $d \geq 3$, deciding the tensor rank of a given tensor becomes a challenging problem, and it is even known to be an NP-hard problem \cite{hastad1990, hillar2013}. For this reason, studying the tensor rank of explicit tensors is of fundamental interest.

In this paper, we focus on the following tensors. Let $\{e_1,\ldots,e_n\}$ be the standard basis of $\mathbb{C}^n$.
\begin{itemize}
    \item \emph{Permanent tensors}: $\operatorname{perm}_n:=\sum_{\sigma \in \mathfrak{S}_n} e_{\sigma(1)} \otimes e_{\sigma(2)} \otimes \cdots \otimes e_{\sigma(n)} \in (\mathbb{C}^n)^{\otimes n}$.
    \item  \emph{Monomials}: $x_1^{a_1}\cdots x_n^{a_n} \in \mathbb{C}[x_1,\ldots,x_n]_{d}$.
    \item  \emph{Elementary symmetric polynomials}: $\sigma_{d,n}:=\sum_{1 \leq i_1<\cdots<i_d \leq n}x_{i_1}\cdots x_{i_d} \in \mathbb{C}[x_1,\ldots,x_n]_d$.
\end{itemize}
The permanent tensor $\operatorname{perm}_n$ is the polarization of the square-free monomial $x_1\cdots x_n$ if we identify each variable $x_i$ with the vector $e_i$ for each $i \in \{1,\ldots,n\}$. Thus, monomials and elementary symmetric polynomials are two natural generalizations of the permanent tensor. For this reason, in this paper we study this family of tensors altogether.

From an algebro-geometric perspective, the tensor rank (resp., Waring rank) of a tensor $T$ (resp., homogeneous polynomial $F$) is the smallest number of reduced points in a Segre variety (resp., Veronese variety) whose linear span contains $T$ (resp., $F$). Replacing finite sets of reduced points by zero-dimensional schemes gives rise to the corresponding  \emph{cactus} analogues, called the \emph{cactus rank} and the \emph{cactus Waring rank}, which we denote by $\mathbf{cR}(T)$ and $\mathbf{cR}_S(F)$, respectively. By definition, we have  $\mathbf{cR}(T) \leq \mathbf{R}(T)$ and $\mathbf{cR}_S(F) \leq \mathbf{R}_S(F)$. We address more details in Section \ref{section:ranks and apolarity lemmas}.

Previously, the tensor rank and cactus rank of permanent tensors, monomials, and elementary symmetric polynomials had been determined in only a few cases. For permanent tensors $\operatorname{perm}_n$, the tensor rank was recently determined for $n=5$ in \cite{han2026permanent} but remained unknown for $n \geq 6$. The only known upper bounds on their cactus rank were those provided by the tensor rank. For monomials and elementary symmetric polynomials, although substantial progress had been made in the symmetric setting in \cite{carlini2012solution, lee2016power, ranestad2011rank}, their tensor rank and cactus rank remained largely undetermined, with the known general upper bounds inherited from their symmetric counterparts. We refer to Sections \ref{subsection:previous results, permanent tensor}, \ref{subsection:previous results, monomials} and \ref{subsection:previous results, elementary symmetric polynomials} for further details. The main contribution of this paper is the following theorem.

\begin{theorem}\label{theorem:main theorem}
    Let $n,d,k \in \mathbb{Z}_{\geq 1}$ with $d \leq n$.
    \begin{itemize}
        \item [(\romannumeral1)] $\mathbf{cR}(\operatorname{perm}_n)=\mathbf{R}(\operatorname{perm}_n)=2^{n-1}$.
        \item [(\romannumeral2)] $\mathbf{cR}(x_1^{a_1}\cdots x_n^{a_n})=\prod_{i=1}^{n-1}(a_i+1)$, where $1 \leq a_1 \leq \cdots \leq a_n$.
        \item [(\romannumeral3)] $\mathbf{cR}(\sigma_{d,n})=\mathbf{R}(\sigma_{d,n})=\begin{cases}
            \sum_{i=0}^k {n \choose i} & \text{if}~d=2k+1,\\
            \sum_{i=0}^k {n \choose i}-{n-1 \choose k-1} & \text{if}~d=2k.
        \end{cases}$
    \end{itemize}
\end{theorem}

The main tool used in the proof of this theorem is \emph{multigraded apolarity theory}. In brief, the classical apolarity theory relates the Waring rank of a homogeneous polynomial $F$ to the smallest size of a set of reduced points in a Veronese variety, whose ideal is contained in the \emph{apolar ideal} of $F$; see \cite{iarrobino1999power}. This theory has also been generalized to the tensor rank (in fact, to a more general notion of rank) in \cite{galazka2023multigraded} with the terminology of multigraded apolarity. For more details, see Section \ref{section:ranks and apolarity lemmas}.

For a symmetric tensor $T$, we have $\mathbf{R}(T) \leq \mathbf{R}_S(T)$ and $\mathbf{cR}(T) \leq \mathbf{cR}_S(T)$ by definition. In \cite{comon2008symmetric}, it has been conjectured that the equality $\mathbf{R}(T) = \mathbf{R}_S(T)$ holds for every symmetric tensor $T$ which is now called \emph{Comon's conjecture}. Motivated by this conjecture, one may ask whether the equality $\mathbf{cR}(T) = \mathbf{cR}_S(T)$ holds for every symmetric tensor $T$. We call it the \emph{cactus version} of Comon's conjecture. For more details, see Section \ref{subsection:Variants of Comon's conjecture}. Since the ranks determined in Theorem \ref{theorem:main theorem} coincide with the corresponding symmetric counterparts, we have the following theorem.

\begin{theorem}\label{theorem:main corollary}
    Let $n,d,k \in \mathbb{Z}_{\geq 1}$ be positive integers with $d \leq n$.
    \begin{itemize}
        \item [(\romannumeral1)] $\mathbf{cR}_S(\operatorname{perm}_n)=\mathbf{cR}(\operatorname{perm}_n)$ and $\mathbf{R}_S(\operatorname{perm}_n)=\mathbf{R}(\operatorname{perm}_n)$.
        \item [(\romannumeral2)] $\mathbf{cR}_S(x_1^{a_1}\cdots x_n^{a_n})=\mathbf{cR}(x_1^{a_1}\cdots x_n^{a_n})$.
        \item [(\romannumeral3)] $\mathbf{cR}_S(\sigma_{d,n})=\mathbf{cR}(\sigma_{d,n})$ and $\mathbf{R}_S(\sigma_{d,n})=\mathbf{R}(\sigma_{d,n})$.
    \end{itemize}
\end{theorem}

In fact, for Theorem \ref{theorem:main theorem}.(\romannumeral3) and Theorem \ref{theorem:main corollary}.(\romannumeral3), we also improve the upper bound of the Waring rank of elementary symmetric polynomials of even degree. For this, we find a new Waring decomposition of $\sigma_{4,5}$ using a neural-network approach, and then we generalize this decomposition to all elementary symmetric polynomials of even degree; see Section \ref{subsection:Improved upper bounds}. If we write Theorem \ref{theorem:main corollary} from a point-of-view of Comon's conjecture, we obtain the following corollary.

\begin{corollary}\label{corollary:Comon's conjecture}
    The cactus version of Comon's conjecture holds for both monomials and elementary symmetric polynomials. Furthermore, Comon's conjecture holds for elementary symmetric polynomials.
\end{corollary}

The organization of this paper is as follows. In Section \ref{section:Preliminaries}, we review several notions of ranks and the corresponding apolarity lemmas, then introduce several variants of Comon's conjecture. Moreover, we explain a framework for improving the lower bounds on the ranks that will be used to prove Theorem \ref{theorem:main theorem}. In Section \ref{section:Permanent Tensor}, we determine both the cactus rank and the tensor rank of permanent tensors using this framework. Although this result will follow from more general results in later sections, we prove it separately as a useful warm-up for the arguments to come. In Section \ref{section:Monomials}, we determine the cactus rank of monomials. In Section \ref{section:Elementary Symmetric Polynomials}, we determine both the cactus rank and the tensor rank of elementary symmetric polynomials. Furthermore, we also determine the Waring rank of elementary symmetric polynomials of even degree, which had remained open unlike the odd degree case. In addition, we discuss the identifiability of elementary symmetric polynomials.

\section*{Acknowledgements}

J.-H. J. was supported by the Novo Nordisk Foundation (grant NNF20OC0059939). T.~Kim was supported by the National Research Foundation of Korea (NRF) grant funded by the Korea government (MSIT) (No. RS-2022-NR070839 \&\,RS-2024-00342939 \&\,RS-2025-25436769 \&\,RS-2026-25537933 \&\,RS-2026-25504546). Y. Kim was supported by NRF grant funded by the Korean government (NRF-2022R1C1C1010052). K. Han, Y. Kim, and S. Sim were supported by NRF grant funded by the Korea government (MSIT) (No. RS-2024-00414849).

\section{Preliminaries}\label{section:Preliminaries}

\subsection{Notation and convention}

Throughout this paper, the base field is the complex number field $\mathbb{C}$ unless stated otherwise. We use $V$ and $V_i$ to denote finite-dimensional vector spaces. We write $[n]:=\{1,2,\ldots,n\}$. For a subset $I \subset [n]$, we let $I^c$ denote the complement of $I$ in $[n]$, and let $\mathbf{1}_I$ be the indicator vector in $\mathbb{C}^n$ with respect to $I$, that is,
\begin{equation*}
    (\mathbf{1}_I)_i=\begin{cases}
        1 & \text{if}~i. \in I\\
        0 & \text{otherwise.}
    \end{cases}
\end{equation*} 
We let $\mathfrak{S}_n$ denote the symmetric group on $n$ letters. 

\subsection{Ranks and apolarity lemmas} \label{section:ranks and apolarity lemmas}

First, we review classical apolarity theory for Waring rank of homogeneous polynomials. Let $V$ be a vector space with basis $\{{x_1},\ldots,x_n\}$, and let $\{{y_1},\ldots,y_n\}$ be its dual basis. By identifying each $y_i$ with $\frac{\partial}{\partial x_i}$, we can identify the symmetric algebra $S(V^*)=\mathbb{C}[y_1,\ldots,y_n]$ with the algebra $\mathbb{C}[\frac{\partial}{\partial x_1},\ldots,\frac{\partial}{\partial x_n}]$ of differential operators on $x_1,\ldots,x_n$. Classical apolarity theory is the study of the action of $\mathbb{C}[\frac{\partial}{\partial x_1},\ldots,\frac{\partial}{\partial x_n}]$ on the symmetric algebra $S(V)=\mathbb{C}[x_1,\ldots,x_n]$, which is described by 
\begin{equation*}
    \circ:S^kV^* \times S^dV \rightarrow S^{d-k}V,~(\phi,F) \mapsto \phi \circ F:=\phi\left(\frac{\partial}{\partial x_1},\ldots, \frac{\partial}{\partial x_n}\right)F(x_1,\ldots,x_n).
\end{equation*}
For a homogeneous polynomial $F \in S^dV$, the set $\operatorname{Ann}(F):=\{\phi \in S(V^*)~|~\phi \circ F=0\}$ is an ideal, which is called the \emph{apolar ideal} of $F$. The classical apolarity lemma is as follows.

\begin{lemma}[Classical apolarity lemma, see {\cite[Lemma 1.15]{iarrobino1999power}}]
    Let $F \in S^dV$, and let $I_Z \subseteq S(V^*)$ be the defining ideal of a finite set of reduced points $Z=\{[L_1],\ldots,[L_r]\} \subset \mathbb{P}V$. Then $I_Z \subseteq \operatorname{Ann}(F)$ if and only if $F=\sum_{i=1}^r \lambda_iL_i^d$ for some $\lambda_1,\ldots,\lambda_r \in \mathbb{C}$.
\end{lemma}

In this lemma, the expression $F=\sum_{i=1}^r \lambda_iL_i^d$ is a Waring decomposition of $F$, and hence the smallest $r$ such that $I_Z \subseteq \operatorname{Ann}(F)$ for a set $Z$ of $r$ reduced points in $\mathbb{P}V$ is the Waring rank of $F$. Here, the number of points in $Z$ is the same as the degree of $Z$. If we consider a zero-dimensional scheme instead of a finite set of reduced points, then we obtain the notion of \emph{cactus Waring rank}, which was introduced in \cite{iarrobino1999power} with the terminology of \emph{scheme length}. For a zero-dimensional scheme $Z \subset \mathbb{P}V$ and the irrelevant ideal $B$ of $\mathbb{P}V$, we let $I_Z$ denote the $B$-saturated homogeneous ideal defining $Z$.

\begin{definition}[Cactus Waring rank, see {\cite[Definition 5.1]{iarrobino1999power}}]\label{definition:cactus Waring rank}
    Let $F \in S^dV$. The number
    \begin{equation*}
        \mathbf{cR}_S(F):=\min\{\deg Z~|~\exists~\text{a zero-dimensional scheme}~Z \subset \mathbb{P}V~\text{such that}~I_Z \subseteq \operatorname{Ann}(F)\}
    \end{equation*}
    is called the \emph{cactus Waring rank} of $F$.
\end{definition}

In this definition, the condition that $I_Z \subseteq \operatorname{Ann}(F)$ is equivalent with the condition that $F \in \langle \nu_d(Z) \rangle$, where $\nu_d(\cdot)$ denotes the $d$-th Veronese embedding, by the apolarity lemma for cactus Waring rank described on \cite[Lemma 1]{bernardi2018polynomials}.

Moreover, the classical apolarity lemma has been generalized to tensor rank (in fact, more generally to ranks derived from projective toric varieties) in \cite{galazka2023multigraded}. Consider a $\mathbb{Z}^d$-graded algebra
\begin{equation*}
    S(V_1^*) \otimes \cdots \otimes S(V_d^*).
\end{equation*}
Similarly to the classical apolar action, we may define the apolar action of this multigraded algebra to $V_1 \otimes \cdots \otimes V_d$ by
\begin{equation*}
    \begin{aligned}
        (S^{k_1}V_1^* \otimes \cdots \otimes S^{k_d}V_d^*) \times (V_1 \otimes \cdots \otimes V_d) &\rightarrow S^{1-k_1}V_1 \otimes \cdots \otimes S^{1-k_d}V_d,\\
        (\phi_1 \otimes \cdots \otimes \phi_d,v_1 \otimes \cdots \otimes v_d)&\mapsto (\phi \circ v_1)\otimes \cdots \otimes (\phi \circ v_d),
    \end{aligned}
\end{equation*}
and extend it bilinearly.
If one of $k_i$ is bigger than $1$, then obviously the result of this action is a zero tensor. For a tensor $T \in V_1 \otimes \cdots \otimes V_d$, the set
\begin{equation*}
    \operatorname{Ann}(T):=\{\phi \in S(V_1^*)\otimes \cdots \otimes S(V_d^*)~|~\phi \circ T=0\}
\end{equation*}
is an ideal, and we call it the \emph{apolar ideal} of $T$. The multigraded apolarity lemma is as follows.

\begin{lemma}[Multigraded apolarity lemma, see {\cite[Theorem 1.4]{galazka2023multigraded}}]
    Let $T \in V_1 \otimes \cdots \otimes V_d$, and let $I_Z \subseteq S(V_1^*) \otimes \cdots \otimes S(V_d^*)$ be the defining ideal of a finite set of reduced points
    \begin{equation*}
        Z=\{([v_{1,1}],\ldots,[v_{1,d}]),\ldots,([v_{r,1}],\ldots,[v_{r,d}])\}\subset \mathbb{P}V_1 \times \cdots \times \mathbb{P}V_d.
    \end{equation*}
    Then $I_Z \subseteq \operatorname{Ann}(T)$ if and only if $T=\sum_{i=1}^r \lambda_i v_{i,1}\otimes \cdots \otimes v_{i,d}$ for some $\lambda_1,\ldots,\lambda_r \in \mathbb{C}$.
\end{lemma}

In this lemma, the expression $T=\sum_{i=1}^r \lambda_i v_{i,1}\otimes \cdots \otimes v_{i,d}$ is a tensor decomposition of $T$, and hence the smallest $r$ such that $I_Z \subseteq \operatorname{Ann}(T)$  for a set $Z$ of $r$ reduced points in $\mathbb{P}V_1 \times \cdots \times \mathbb{P}V_d$ is the tensor rank of $T$. As above, if we consider a zero-dimensional scheme instead of a finite set of reduced points, then we obtain the notion of \emph{cactus rank}. For a zero-dimensional scheme $Z \subset \mathbb{P}V_1 \times \cdots \times \mathbb{P}V_d$ and the irrelevant ideal $B$ of $\mathbb{P}V_1 \times \cdots \times \mathbb{P}V_d$, we let $I_Z$ denote the $B$-saturated multihomogeneous ideal defining $Z$.

\begin{definition}[Cactus rank]\label{definition:cactus rank}
    Let $T \in V_1 \otimes \cdots \otimes V_d$. The number
    \begin{equation*}
        \mathbf{cR}(T):=\min\{\deg Z~|~\exists~\text{a zero-dimensional scheme}~Z \subset \mathbb{P}V_1 \times \cdots \times \mathbb{P}V_d~\text{such that}~I_Z \subseteq \operatorname{Ann}(T)\}
    \end{equation*}
    is called the \emph{cactus rank} of $T$.
\end{definition}

In this definition, the condition that $I_Z \subseteq \operatorname{Ann}(T)$ is equivalent to the condition that $T \in \langle \operatorname{Seg}(Z)\rangle$, where $\operatorname{Seg}(\cdot)$ denotes the Segre embedding, by the multigraded apolarity lemma for zero-dimensional schemes described on \cite[Theorem 1.4]{galazka2023multigraded}.

\begin{remark}[Saturated ideal]\label{remark:saturated ideal}
    By \cite[Proposition 3.3 and Remark 4.8]{galazka2023multigraded}, the apolarity conditions in  Definitions \ref{definition:cactus Waring rank} and \ref{definition:cactus rank} may be formulated using $B$-saturated (multi)homogeneous ideals defining zero-dimensional schemes. Moreover, since both $\mathbb{P}V$ and $\mathbb{P}V_1 \times \cdots \times \mathbb{P}V_d$ are smooth toric varieties, such a $B$-saturated ideal is uniquely determined by the corresponding zero-dimensional scheme.
\end{remark}

\subsection{Variants of Comon's conjecture}\label{subsection:Variants of Comon's conjecture}

From the definition, for a symmetric tensor $T$, we have that
\begin{equation*}
    \mathbf{R}(T) \leq \mathbf{R}_S(T)~\text{and}~\mathbf{cR}(T) \leq \mathbf{cR}_S(T).
\end{equation*}
Comon's conjecture states that the equality $\mathbf{R}(T) = \mathbf{R}_S(T)$ holds for every symmetric tensor $T$; see \cite{comon2008symmetric}. A purported counterexample of this conjecture over $\mathbb{C}$ had been first proposed in \cite{shitov2018counterexample}, but an error in the argument was later pointed out in \cite{Erratum}. On the other hand, following the framework introduced in \cite{shitov2018counterexample}, a counterexample which holds over $\mathbb{R}$ and another counterexample which holds over $\mathbb{Q}, \mathbb{R}$, and $\mathbb{C}$ were constructed in \cite{wang2023lower} and \cite{lovitz2026counterexample}, respectively. Despite these counterexamples, there has been considerable effort to identify symmetric tensors for which Comon's conjecture still hold; see, for example, \cite{comon2008symmetric, friedland2016remarks, zhang2016comon}. Thus, although Comon's conjecture is false in general, determining natural families of symmetric tensors for this conjecture hold remains an important problem.

Several variants of Comon's conjecture have been considered by replacing either the symmetry condition or the notion of rank. The partially symmetric variants were studied in \cite{gesmundo2019partially}. They ask whether the symmetric rank of a symmetric tensor coincides with its specific \emph{partially symmetric rank}. The partially symmetric versions are weaker than the original conjecture, since the partially symmetric rank of a symmetric tensor is always between its tensor rank and its Waring rank. In addition, the border version was studied in \cite{buczynski2013determinantal, mandziuk2026symmetrization}. They ask whether the \emph{border Waring rank} of a symmetric tensor coincides with its \emph{border rank}. The border version is particularly interesting from an algebro-geometric perspective, since the question of border rank is directly related to membership problem for secant varieties. For more details on border ranks and secant varieties, we refer to \cite{landsberg2012tensors}. Similarly, one may consider a cactus analogue, asking whether the cactus Waring rank of a symmetric tensor coincides with its cactus rank as in the following problem.

\begin{problem}
    For a symmetric tensor $T$, determine whether the equality $\mathbf{cR}(T)=\mathbf{cR}_S(T)$ holds.
\end{problem}

In this paper, we prove that the equality holds for permanent tensors, monomials, and elementary symmetric polynomials, and moreover that Comon's conjecture itself also holds for permanent tensors and elementary symmetric polynomials, as in Theorem \ref{theorem:main corollary} and Corollary \ref{corollary:Comon's conjecture}.

\subsection{Framework for improving lower bounds}\label{subsection:framework for improving lower bounds}

We explain the framework for improving lower bounds on cactus rank of a tensor, which we will use when proving Theorem \ref{theorem:main theorem} in the following sections. 

Let $T \in V_1 \otimes \cdots \otimes V_d$ be a nonzero tensor in which we are interested. Let $B$ denote the irrelevant ideal of $\mathbb{P}V_1 \times \cdots \times \mathbb{P}V_d$. Assume that a zero-dimensional scheme $Z \subset \mathbb{P}V_1 \times \cdots \times \mathbb{P}V_d$ gives the cactus rank of $T$, that is, the $B$-saturated multihomogeneous ideal $I_Z \subseteq S(V_1^*) \otimes \cdots \otimes S(V_d^*)$ defining $Z$ satisfies
\begin{equation*}
    \mathbf{cR}(T)=\deg Z \quad \text{and} \quad I_Z \subseteq \operatorname{Ann}(T).
\end{equation*} 

\subsubsection{Multigraded Hilbert function}

If $I \subset S(V_1^*) \otimes \cdots \otimes S(V_d^*)$ is a multihomogeneous ideal, then $A_{I}:=(S(V_1^*) \otimes \cdots \otimes S(V_d^*))/I$ is a $\mathbb{Z}^d$-graded algebra. In this case, the \emph{multigraded Hilbert function} on $A_{I}$ is defined by $\operatorname{HF}(A_{I};\mathbf{a}):=\dim (A_{I})_{\mathbf{a}}=\dim (S(V_1^*)\otimes \cdots \otimes S(V_d^*))_{\mathbf{a}}-\dim I_{\mathbf{a}}$ for each $\mathbf{a} \in \mathbb{Z}_{\geq 0}^d$. We use the following well-known lemma.

\begin{lemma}[see {\cite[Proposition 1.9]{sidman2004multigraded} and \cite[Remark 2.15]{gesmundo2019partially}}]\label{lemma:lower bound via Hilbert function}
    For a zero-dimensional scheme $Z$,
    \begin{equation*}
       \deg Z \geq \operatorname{HF}(A_{I_Z};\mathbf{a})~~\text{for all}~~\mathbf{a} \in \mathbb{Z}_{\geq 0}^d.
    \end{equation*}
\end{lemma}

\subsubsection{Base-point-freeness}

Let $\mathbf{a} \in \mathbb{Z}_{\geq 0}^d$. A vector space $\operatorname{Ann}(T)_{\mathbf{a}}$ is said to be \emph{base-point-free} if there is no point in $\mathbb{P}V_1 \times \cdots \times \mathbb{P}V_d$ at which all elements in $\operatorname{Ann}(T)_{\mathbf{a}}$ vanish. Assume that it is proved that $\operatorname{Ann}(T)_{\mathbf{a}}$ is base-point-free. Let $\operatorname{supp}(Z)$ denote the support of $Z$. Consider the set 
    \begin{equation*}
        \bigcup_{z \in \operatorname{supp}(Z)}\{l \in \operatorname{Ann}(T)_{\mathbf{a}}~|~l(z)=0\}.
    \end{equation*}
Since $|\operatorname{supp}(Z)|<\infty$ and $\operatorname{Ann}(T)$ is base-point-free, this set cannot cover all of $\operatorname{Ann}(T)_{\mathbf{a}}$. Hence, there exists $l \in \operatorname{Ann}(T)_{\mathbf{a}}$ such that $l(z) \neq 0$ for all $z \in \operatorname{supp}(Z)$.

\begin{lemma}\label{lemma:non-zero-divisor}
    In the above setting, the element $l$ is not a zero-divisor on $A_{I_Z}$.
\end{lemma}
\begin{proof}
    From the construction, we have that $\operatorname{supp}(I_Z+(l))=\emptyset$ . Hence, we obtain $B^N \subseteq I_Z+(l_i)$ for some $N$ by the Toric Weak Nullstellensatz (see \cite[Proposition 5.2.6]{cox2011toric}). If $f\cdot l \in I_Z$, then $fB^N \subset f I_Z+(f\cdot l) \subset I_Z$, and so $f \in I_Z:B^N \subset I_Z:B^{\infty}=I_Z$.
\end{proof}

\subsubsection{Short exact sequence}

Let $N \in \mathbb{Z}_{\geq 1}$, and assume that $l_i \in \operatorname{Ann}(T)$ is not a zero-divisor in $A_{I_Z}$ with $\deg(l_i)=\mathbf{a}_i \in \mathbb{Z}_{\geq 0}^d$ for each $i \in [N]$. Then, for every $\mathbf{b} \in \mathbb{Z}_{\geq 0}^d$, we obtain a short exact sequence
\begin{equation*}
    0 \rightarrow (A_{I_Z})_{\mathbf{b}-\mathbf{a}_i} \xrightarrow{\cdot l_i}(A_{I_Z})_{\mathbf{b}} \rightarrow (A_{I_Z+(l_i)})_{\mathbf{b}} \rightarrow 0.
\end{equation*}
Hence, for every $\mathbf{b} \in \mathbb{Z}_{\geq 0}^d$, we obtain the equality
\begin{equation*}
    \operatorname{HF}(A_{I_Z+(l_i)};\mathbf{b})=\operatorname{HF}(A_{I_Z};\mathbf{b})-\operatorname{HF}(A_{I_Z};\mathbf{b}-\mathbf{a}_i).
\end{equation*}
Therefore, we obtain that
\begin{equation*}
    \begin{aligned}
        \mathbf{cR}(T) 
        &\geq \operatorname{HF}\left(A_{I_Z};\sum_{i=1}^N \mathbf{a}_i\right)\\
        &=\sum_{m=1}^N\left(\operatorname{HF}\left(A_{I_Z};\sum_{i=1}^m \mathbf{a}_i\right)-\operatorname{HF}\left(A_{I_Z};\sum_{i=1}^{m-1}\mathbf{a}_i\right)\right)+\operatorname{HF(A_{I_Z};\mathbf{0})}\\
        &=\sum_{m=1}^N\operatorname{HF}\left(A_{I_Z+(l_m)};\sum_{i=1}^m\mathbf{a}_i\right)+\operatorname{HF}(A_{I_Z};\mathbf{0})\\
        &\geq \sum_{m=1}^N\operatorname{HF}\left(A_{\operatorname{Ann}(T)};\sum_{i=1}^m\mathbf{a}_i\right)+1,
    \end{aligned}
\end{equation*}
where the first inequality is from Lemma \ref{lemma:lower bound via Hilbert function} and the last inequality holds because $I_Z+(l_m) \subseteq \operatorname{Ann}(T)$ for each $m \in [N]$ and $T$ is a nonzero tensor.

\subsubsection{Catalecticant rank}

Let $\mathbf{a}=(a_1,\ldots,a_d) \in \mathbb{Z}_{\geq 0}^d$. If one of $a_i$ is bigger than $1$, then $(A_{\operatorname{Ann}(T)})_{\mathbf{a}}=0$. Now, assume that $0 \leq a_i \leq 1$ for each $i \in [d]$. Let $I=\{i \in [d]~|~a_i=1\}$. Then we have that
\begin{equation*}
    \operatorname{Ann}(T)_{\mathbf{a}}=\ker\left(C_I(T):\bigotimes_{i \in I} V_i^* \rightarrow \bigotimes_{j \in I^c} V_j,~\theta \mapsto \theta \circ T\right).
\end{equation*}
Thus, we have that
\begin{equation*}
    \dim(A_{\operatorname{Ann}(T)})_{\mathbf{a}}=\operatorname{rank}(C_I(T)).
\end{equation*}
The map $C_I(T)$ is called the \emph{catalecticant map} of $T$ in multidegree $\mathbf{a}$, and its rank is called the \emph{catalecticant rank} of $T$ in multidegree $\mathbf{a}$.

\subsubsection{Framework}\label{subsubsection:framework}

Considering the arguments above, we will follow the framework for improving lower bound for the cactus rank of $T$:
\begin{itemize}
    \item [(\romannumeral1)] Compute $\dim(A_{\operatorname{Ann}(T)})_{\mathbf{a}}$ for all $\mathbf{a} \in \mathbb{Z}_{\geq 0}^d$ using the catalecticant rank.
    \item [(\romannumeral2)] Find the multidegrees $\mathbf{a}_1,\ldots,\mathbf{a}_N \in \mathbb{Z}_{\geq 0}^d$ such that $\operatorname{Ann}(T)_{\mathbf{a_i}}$ is base-point-free for each $i \in [N]$.
    \item [(\romannumeral3)] Get the lower bound $\mathbf{cR}(T) \geq \sum_{m=1}^N \operatorname{HF}(A_{\operatorname{Ann}(T)};\sum_{i=1}^m \mathbf{a}_i)+1$.
\end{itemize}

\begin{remark}[Framework for tensor rank]
    The same arguments apply when the zero-dimensional scheme $Z$ is replaced by a finite set of reduced points. Hence, one may follow exactly the same framework to improve lower bound for the tensor rank of $T$.
\end{remark}

\section{Permanent Tensors}\label{section:Permanent Tensor}

Consider $\operatorname{perm}_n$ as an element in $V_1 \otimes \cdots \otimes V_n$ where $V_1=\cdots=V_n=\mathbb{C}^n$. When there is no need to distinguish between the factors, we simply write $V$ instead of $V_i$.

\subsection{Previous results}\label{subsection:previous results, permanent tensor}

The best known upper bound for $\mathbf{R}(\operatorname{perm}_n)$ and $\mathbf{R}_S(\operatorname{perm}_n)$, due to \cite{glynn2010permanent}, is as follows: 
\begin{equation*}
    \mathbf{R}(\operatorname{perm}_n) \leq \mathbf{R}_S(\operatorname{perm}_n) \leq 2^{n-1}.
\end{equation*}
This upper bound was proved by providing a specific Waring decomposition, commonly known as \emph{Glynn's formula}. For the previous results on the exact values of its cactus Waring rank and Waring rank, see Section \ref{subsection:previous results, monomials}.

For $\operatorname{perm}_3$, it was shown in \cite{ilten2016product} that
\begin{equation*}
    \mathbf{R}(\operatorname{perm}_3)=4.
\end{equation*}
It was determined by proving that the product rank of $3 \times 3$ permanent polynomial is exactly $4$, because the product rank is always at most $\mathbf{R}(\operatorname{perm}_3)$. For $\operatorname{perm}_4$, it was shown in \cite{han2025recursive} that
\begin{equation*}
    \mathbf{R}(\operatorname{perm}_4)=8.
\end{equation*}
It was proved by using a flattening method called recursive Koszul flattening (or higher-order Koszul flattening). Very recently, for $\operatorname{perm}_5$, it was shown in \cite{han2026permanent} that
\begin{equation*}
    \mathbf{R}(\operatorname{perm}_5)=16.
\end{equation*}
It was proved by investigating $\mathbf{R}(\operatorname{perm}_5-S)$ for decomposable tensors $S$. In \cite{han2025recursive}, it was also proved that
\begin{equation*}
    \mathbf{R}(\operatorname{perm}_6) \geq 29~~\text{and}~~\mathbf{R}(\operatorname{perm}_7) \geq 55
\end{equation*}
using the recursive Koszul flattening method, but no computational results were obtained for $n \geq 8$. For such $n \geq 8$, the best previously known lower bound for $\mathbf{R}(\operatorname{perm}_n)$, due to \cite{houston2024bell}, is as follows:
\begin{equation*}
    \mathbf{R}(\operatorname{perm}_n) \geq {n \choose \lfloor n/2 \rfloor}+1.
\end{equation*}

\subsection{Improved lower bounds}

In this section, we prove that $\mathbf{cR}(\operatorname{perm}_n)\geq 2^{n-1}$ using the framework described in Section \ref{subsubsection:framework}. Then, by Glynn's formula, we obtain 
\begin{equation*}
    \mathbf{cR}(\operatorname{perm}_n)=\mathbf{R}(\operatorname{perm}_n)=2^{n-1}.
\end{equation*}

\begin{lemma}\label{lemma:permanent rank of catalecticant}
    For every $I \subset [n]$, the dimension of $(A_{\operatorname{Ann}(\operatorname{perm}_n)})_{\mathbf{1}_I}$ is
    \begin{equation*}
        \dim (A_{\operatorname{Ann}(\operatorname{perm}_n)})_{\mathbf{1}_I}={n \choose |I|}.
    \end{equation*}
\end{lemma}
\begin{proof}
    Let $I \subset [n]$. Since 
    \begin{equation*}
        \operatorname{Ann}(\operatorname{perm}_n)_{\mathbf{1}_I}=\ker\left(C_I(\operatorname{perm}_n):\bigotimes_{i \in I} V_i^* \rightarrow \bigotimes_{j \in I^c}V_j,~\theta \rightarrow \theta \circ \operatorname{perm}_n\right),
    \end{equation*}
    we obtain
    \begin{equation*}
        \dim(A_{\operatorname{Ann}(\operatorname{perm}_n)})_{\mathbf{1}_I}=\operatorname{rank}(C_I(\operatorname{perm}_n)).
    \end{equation*}
    Consider a standard basis element $\bigotimes_{i \in I} e_{j_i}^*$ of $\bigotimes_{i \in I}V_i^*$. If $j_i=j_{i'}$ for some distinct $i,i' \in I$, then $\bigotimes_{i\in I}e_{j_i}^* \in \ker(C_I(\operatorname{perm}_n))$. Assume that $j_i$ are pairwise distinct, and let $E=\bigcup_{i \in I}\{j_i\}$. Then $|E|=|I|$. Since $\operatorname{perm}_n$ is symmetric, the result vector $(\bigotimes_{i \in I}e_{j_i}^*)(\operatorname{perm}_n)$ depends only on the set $E$. In addition, if $E=\bigcup_{i \in I}\{j_i\}$ and $E'=\bigcup_{i \in I}\{j_i'\}$ are different for another basis element $\bigotimes_{i \in I} e_{j_{i}'}^*$ on which $j_{i}'$ are pairwise distinct, then the vectors 
    \begin{equation*}
        \left(\bigotimes_{i \in I}e_{j_i}^*\right)(\operatorname{perm}_n)~\text{and}~\left(\bigotimes_{i \in I}e_{j_{i}'}^*\right)(\operatorname{perm}_n)
    \end{equation*}
    are different standard basis elements in $S^{n-|I|}V$. Thus, we obtain
    \begin{equation*}
        \operatorname{rank}(C_I(\operatorname{perm}_n))={n \choose |I|}.
    \end{equation*}
\end{proof}

\begin{lemma}\label{lemma:permanent base point free}
    Let $i,j \in [n]$ be distinct. Then $\operatorname{Ann}(\operatorname{perm}_n)_{\mathbf{1}_{\{i,j\}}}$ is base-point-free.
\end{lemma}
\begin{proof}
    Consider the elements 
    \begin{equation*}
        e_a^* \otimes e_a^*,~e_b^* \otimes e_c^*-e_c^*\otimes e_b^* \in \operatorname{Ann}(\operatorname{perm}_n)_{\mathbf{1}_{\{i,j\}}},~1 \leq a \leq n,~1 \leq b<c \leq n.
    \end{equation*}
    Suppose that, for nonzero vectors $\mathbf{v}=(v_1,\ldots,v_n)$ and $\mathbf{w}=(w_1,\ldots,w_n)$, all of the elements above vanish at the point $([\mathbf{v}],[\mathbf{w}]) \in \mathbb{P}(V_i) \times \mathbb{P}(V_j)$. Then $v_aw_a$ for all $a \in [n]$. In addition, $\mathbf{v}$ and $\mathbf{w}$ are linearly dependent, that is, $\mathbf{v}=\lambda \mathbf{w}$ for some $\lambda \neq 0$. Hence, $\lambda w_a^2=0$ for all $a \in [n]$. This is a contradiction.
\end{proof}

\begin{theorem}
    $\mathbf{cR}(\operatorname{perm}_n)\geq 2^{n-1}$.
\end{theorem}
\begin{proof}
   Let 
    \begin{equation*}
        \mathbf{a}_{i}=(0,\ldots,0,\underbrace{1}_{(2i-1)\text{-th}},~\underbrace{1}_{(2i)\text{-th}},0,\ldots,0)
    \end{equation*}
    for each $i=1,2,\ldots,\lfloor n/2 \rfloor$, and let
    \begin{equation*}
        \mathbf{b}_0=(0,0,\ldots,0),~
        \mathbf{b}_{i}=(\underbrace{1,\ldots,1}_{2i},0,\ldots,0)=\sum_{j=1}^i\mathbf{a}_j
    \end{equation*}
    for each $i=1,2,\ldots,\lfloor n/2 \rfloor$. Let $Z \subset \mathbb{P}V_1 \times \cdots \times \mathbb{P}V_n$ be a minimal zero-dimensional scheme such that
    \begin{equation*}
        I_Z \subseteq \operatorname{Ann}(\operatorname{perm}_n).
    \end{equation*}
    Consider the set 
    \begin{equation*}
        \bigcup_{z \in \operatorname{supp}(Z)}\{l \in \operatorname{Ann}(\operatorname{perm}_n)_{\mathbf{a}_i}~|~l(z)=0\}.
    \end{equation*}
    Since $|\operatorname{supp}(Z)| < \infty$, this set cannot cover all of $\operatorname{Ann}(\operatorname{perm}_n)_{\mathbf{a}_i}$ by Lemma \ref{lemma:permanent base point free}. For each $i=1,\ldots,\lfloor n/2 \rfloor$, pick $l_i \in \operatorname{Ann}(\operatorname{perm}_n)_{\mathbf{a}_i}$ such that $l_i(z) \neq 0$ for all $z \in \operatorname{supp}(Z)$. Then each $l_i$ is a nonzero divisor on $A_{I_Z}$. Hence, we have an exact sequence
    \begin{equation*}
        0 \rightarrow (A_{I_Z})_{\mathbf{b}_{i-1}}\xrightarrow{\cdot l_i} (A_{I_Z})_{\mathbf{b}_i} \rightarrow  (A_{I_Z+(l_i)})_{\mathbf{b}_i} \rightarrow 0,
    \end{equation*}
    and so the equality
    \begin{equation*}
        \operatorname{HF}(A_{I_Z+(l_i)};\mathbf{b}_i)=\operatorname{HF}(A_{I_Z};\mathbf{b}_i)-\operatorname{HF}(A_{I_Z};\mathbf{b}_{i-1}),
    \end{equation*}
    for each $i=1,\ldots,\lfloor n/2 \rfloor$. Since $I_Z + (l_i) \subset \operatorname{Ann}(\operatorname{perm}_n)$, we have  
    \begin{equation*}
        \operatorname{HF}(A_{I_Z+(l_i)};\mathbf{b}_i) \geq \dim (A_{\operatorname{Ann}(\operatorname{perm}_n)})_{\mathbf{b}_i} \geq {n \choose 2i}
    \end{equation*}
    for each $i =1,\ldots,\lfloor n/2 \rfloor$, by Lemma \ref{lemma:permanent rank of catalecticant}. Thus, we obtain
    \begin{equation*}
        \begin{aligned}
            \mathbf{cR}(\operatorname{perm}_n) & \geq \operatorname{HF}(A_{I_Z};\mathbf{b}_{\lfloor n/2 \rfloor})\\
            &=\sum_{i=1}^{\lfloor n/2 \rfloor} (\operatorname{HF}(A_{I_Z};\mathbf{b}_i)-\operatorname{HF}(A_{I_Z};\mathbf{b}_{i-1}))+\operatorname{HF}(A_{I_Z};\mathbf{0})\\
            &\geq \sum_{i=1}^{\lfloor n/2 \rfloor} \operatorname{HF}(A_{I_Z+(l_i)};\mathbf{b}_i)+1\\
            &\geq \sum_{i=1}^{\lfloor n/2 \rfloor} {n \choose 2i}+1\\
            &=2^{n-1},
        \end{aligned}
    \end{equation*}
    where the last equality can be obtained by the binomial expansion $(1+x)^n=\sum_{k=0}^n {n \choose k}x^k$.
\end{proof}

\section{Monomials}\label{section:Monomials}

Consider a monomial $x_1^{a_1}\cdots x_1^{a_n}$, where $1 \leq a_1 \leq \cdots \leq a_n$ and $a_1+\cdots+a_n=d$. Let $\{e_1,\ldots,e_n\}$ be the standard basis of $V:=\mathbb{C}^n$. We identify each variable $x_i$ to the vector $e_i$ for each $i \in [n]$. Then
\begin{equation*}
    D_{a_1,\ldots,a_n}:=\sum_{\substack{(i_1,\ldots,i_d) \in [n]^d\\ |\{j\in[d]|i_j=k\}|=a_k}} e_{i_1} \otimes \cdots \otimes e_{i_d}
\end{equation*}
is the polarization of the monomial $x_1^{a_1}\cdots x_n^{a_n}$ up to nonzero scalar multiple. Consider this symmetric tensor as an element of $V_1 \otimes \cdots \otimes V_d$, where $V_1=\cdots=V_d=V$. Recall that
\begin{equation}\label{eq:inequalities for ranks of monomials}
    \mathbf{cR}(D_{a_1,\ldots,a_n}) \leq \mathbf{R}(D_{a_1,\ldots,a_n}) \leq \mathbf{R}_S(D_{a_1,\ldots,a_n})=\mathbf{R}_S(x_1^{a_1}\cdots x_n^{a_n}).
\end{equation}
If we obtain a lower bound on $\mathbf{cR}(D_{a_1,\ldots,a_n})$, it is also a lower bound on the others. Hence, we improve the lower bound for $\mathbf{cR}(D_{a_1,\ldots,a_n})$ in Section \ref{subsection:improve lower bound on monomials}.

\subsection{Previous results}\label{subsection:previous results, monomials}

The cactus Waring rank of the monomial $x_1^{a_1}\cdots x_n^{a_n}$ is 
\begin{equation}\label{eq:cactus Waring rank of monomial}
    \mathbf{cR}_S(x_1^{a_1}\cdots x_n^{a_n})=\prod_{i=1}^{n-1}(a_i+1)
\end{equation}
by \cite{ranestad2011rank}. It was proved by establishing a proposition that can also be applied to other polynomials: if $\operatorname{Ann}(F)$ is generated in degree $\delta$ for a homogeneous polynomial $F \in S^dV$ and $I_Z \subset \operatorname{Ann}(F)$ for a zero-dimensional scheme $Z \subset \mathbb{P}V$, then $\deg Z \geq \frac{1}{\delta} \deg (S(V^*)/\operatorname{Ann}(F))$.

The Waring rank of the monomial $x_1^{a_1}\cdots x_n^{a_n}$ is
\begin{equation}\label{eq:Waring rank of monomial}
    \mathbf{R}_S(x_1^{a_1}\cdots x_n^{a_n})=\prod_{i=2}^{n}(a_i+1)
\end{equation}
by \cite{carlini2012solution}. It was proved by using the inclusion
$(I_Z:(\frac{\partial}{\partial x_1}))+(\frac{\partial}{\partial x_1}) \subseteq (\operatorname{Ann}(x_1^{a_1}\cdots x_n^{a_n}):(\frac{\partial}{\partial x_1}))+(\frac{\partial}{\partial x_1})$ for a finite set $Z$ of reduced points satisfying $I_Z \subseteq \operatorname{Ann}(x_1^{a_1}\cdots x_n^{a_n})$.

In addition, for the monomial $x_1^{a_1}\cdots x_n^{a_n}$, it was shown in \cite[Theorem 3.8]{gesmundo2019partially} that, for $k \leq a_1$ and a partition $(d_1,\ldots,d_m)$ of $d$ with $d_m=d-k$,
\begin{equation*}
    \mathbf{R}_S(x_1^{a_1}\cdots x_n^{a_n})=\mathbf{R}_{(d_1,\ldots,d_m)}(x_1^{a_1}\cdots x_n^{a_n}),
\end{equation*}
where $\mathbf{R}_{(d_1,\ldots,d_m)}(F)$ denotes the partially symmetric rank of a polynomial $F \in S^dV$ considering it as an element of $S^{d_1}V \otimes \cdots \otimes S^{d_m}V$; see \cite[Definition 1.1]{gesmundo2019partially} for the precise definition. Furthermore, it was shown in \cite[Theorem 3.12]{gesmundo2019partially} that
\begin{equation*}
    \mathbf{cR}_S(x_1^{a_1}\cdots x_n^{a_n})=\mathbf{cR}_{(1,d-1)}(x_1^{a_1}\cdots x_n^{a_n}),
\end{equation*}
where $\mathbf{cR}_{(1,d-1)}(F)$ denotes the partially symmetric cactus rank of a polynomial $F \in S^dV$ considering it as an element of $S^{1}V\otimes S^{d-1}V$; see \cite[Definition 2.16]{gesmundo2019partially} for the precise definition.\footnote{In \cite[Theorem 3.12]{gesmundo2019partially}, it is stated that such an equality holds for an arbitrary partition of $d$. However, this appears to be a typographical error, because the equality is from the first gradient rank of the monomial.} They are proved by introducing the notion of \emph{gradient rank} and investigating the relation between the gradient rank and partially symmetric ranks.

\subsection{Improved lower bounds}\label{subsection:improve lower bound on monomials}

In this section, we prove that $\mathbf{cR}(D_{a_1,\ldots,a_n})\geq \prod_{i=1}^{n-1}(a_i+1)$ using the framework described in Section \ref{subsubsection:framework}. Then, by the inequalities (\ref{eq:inequalities for ranks of monomials}) and the cactus Waring rank of $x_1^{a_1}\cdots x_n^{a_n}$ in (\ref{eq:cactus Waring rank of monomial}), we obtain 
\begin{equation*}
    \mathbf{cR}(D_{a_1,\ldots,a_n})=\prod_{i=1}^{n-1}(a_i+1).
\end{equation*}

\begin{lemma}\label{lemma:monomial, rank of catalecticant} 
    For every $I \subset [d]$, the dimension of $(A_{\operatorname{Ann}(D_{a_1,\ldots,a_n})})_{\mathbf{1}_I}$ is
    \begin{equation*}
        \dim (A_{\operatorname{Ann}(D_{a_1,\ldots,a_n})})_{\mathbf{1}_I}=|\{\alpha:=(\alpha_1,\ldots,\alpha_n) \in \mathbb{Z}_{\geq 0}^n~|~\alpha_1+\cdots+\alpha_n=|I|,~0 \leq \alpha_i \leq a_i~\text{for each}~i \in [n]\}|.
    \end{equation*}
\end{lemma}
\begin{proof}
    Let $I \subset [d]$. Since
    \begin{equation*}
        \operatorname{Ann}(D_{a_1,\ldots,a_n})_{\mathbf{1}_I}=\ker\left(C_I(D_{a_1,\ldots,a_n}):\bigotimes_{i \in I} V_i^* \rightarrow \bigotimes_{j \in I^c}V_j,~\theta \rightarrow \theta \circ D_{a_1,\ldots,a_n}\right),
    \end{equation*}
    we obtain
    \begin{equation*}
        \dim(A_{\operatorname{Ann}(D_{a_1,\ldots,a_n})})_{\mathbf{1}_I}=\operatorname{rank}(C_I(D_{a_1,\ldots,a_n})).
    \end{equation*}
    Consider a standard basis element $\bigotimes_{i \in I} e_{j_i}^*$ of $\bigotimes_{i \in I}V_i^*$. If there exists $j_i \in [n]$ such that the number of vector $e_{j_i}$ that appears on $\bigotimes_{i \in I} e_{j_i}^*$ is strictly bigger than $a_{j_i}$, then $\bigotimes e_{j_i}^* \in \ker(C_I(D_{a_1,\ldots,a_n}))$. Assume that there is no such $j_i$ on $\bigotimes_{i \in I} e_{j_i}^*$. Then $\bigotimes_{i \in I} e_{j_i}^* \notin \operatorname{ker}(C_I(D_{a_1,\ldots,a_n}))$. Let $\alpha_{j_i}$ denote the number of vector $e_{j_i}$ that appears on $\bigotimes_{i \in I} e_{j_i}^*$. Then the sum of such $\alpha_{j_i}$ for all distinct $j_i$ is $|I|$. Since $D_{a_1,\ldots,a_n}$ is symmetric, the result vector $\left(\bigotimes e_{j_i}^*\right)(D_{a_1,\ldots,a_n})$ only depends on the numbers $\alpha_{j_i}$. In addition, let $\bigotimes_{i \in I} e_{j_{i}'}^*$ be another basis element, and assume that there is no $j_i'$ such that the number of vector $e_{j_{i}'}$ that appears on $\bigotimes_{i \in I} e_{j_{i}'}^*$, denoted by $\alpha_{j_i}'$, is strictly bigger than $a_{j_{i}'}$. If the multiplicity vectors $(\alpha_1,\ldots,\alpha_n)$ and $(\alpha_1',\ldots,\alpha_n')$ are different, then the vectors
    \begin{equation*}
        \left(\bigotimes_{i \in I}e_{j_i}^*\right)(D_{a_1,\ldots,a_n})~\text{and}~\left(\bigotimes_{i \in I}e_{j_{i}'}^*\right)(D_{a_1,\ldots,a_n})
    \end{equation*}
    are different standard basis elements in $S^{d-|I|}V$. Thus, we obtain
    \begin{equation*}
        \operatorname{rank}(C_I(D_{a_1,\ldots,a_n}))=|\{(\alpha_1,\ldots,\alpha_n) \in \mathbb{Z}_{\geq 0}^n~|~\alpha_1+\cdots+\alpha_n=|I|,~0 \leq \alpha_i \leq a_i~\text{for each}~i \in [n]\}|.
    \end{equation*}
\end{proof}

\begin{lemma}\label{lemma:monomial, base point free} 
    If $I \subset [d]$ satisfies $|I| \geq a_n+1$, then $\operatorname{Ann}(D_{a_1,\ldots,a_n})_{\mathbf{1}_I}$ is base-point-free.
\end{lemma}
\begin{proof}
    Consider the elements
    \begin{equation}\label{eq:monomial, elements in the annahilator}
        (e_a^*)^{\otimes |I|},~(\underbrace{e_b^*}_{s\text{-th}} \otimes \underbrace{e_c^*}_{t\text{-th}}-\underbrace{e_c^*}_{s\text{-th}}\otimes \underbrace{e_b^*}_{t\text{-th}})\otimes \bigotimes_{j \in I \setminus \{s,t\}}e_{i_j}^* \in \operatorname{Ann}(D_{a_1,\ldots,a_n})_{\mathbf{1}_I},
    \end{equation}
    for all $1 \leq a \leq n$, $1 \leq b,c \leq n$, $s,t \in I$ with $s<t$, and $1 \leq i_j \leq n$. Let $\mathbf{v}^{(i)}=(v_1^{(i)},\ldots,v_n^{(i)}) \in V_i$ be a nonzero vector, for each $i \in I$. Suppose that all of the elements in (\ref{eq:monomial, elements in the annahilator}) vanish at the point $([\mathbf{v}^{(i)}])_{i \in I} \in \prod_{i \in I}\mathbb{P}(V_i)$. Then $v_b^{(s)}v_c^{(t)}-v_c^{(s)}v_b^{(t)}=0$ for all $1 \leq b,c \leq n$, and for all $s,t \in I$ with $s<t$. Hence, $\mathbf{v}^{(s)}=\lambda_{s,t} \mathbf{v}^{(t)}$ for some $\lambda_{s,t} \neq 0$, for all $s,t \in I$ with $s<t$. That is, $[\mathbf{v}^{(i)}]=[\mathbf{v}^{(j)}]$ for all $i,j \in I$. Considering $(e_a^*)^{\otimes |I|}$, we obtain $\prod_{i \in I}v_a^{(i)}=0$ for all $a \in [n]$. Thus, for an $i \in I$ (and hence, for each $i \in I$), we obtain $v_a^{(i)}=0$ for all $a \in [n]$. This is a contradiction.
\end{proof}

\begin{theorem}\label{theorem:cactus rank of monomial}
    $\mathbf{cR}(D_{a_1,...,a_n})\geq \prod_{i=1}^{n-1}(a_i+1)$.
\end{theorem}
\begin{proof}
    Let $m:=\lfloor d/(a_n+1) \rfloor$, and let
    \begin{equation*}
        \mathbf{a}_i=(\underbrace{0,0,\ldots,0}_{(i-1)(a_n+1)},\underbrace{1,1,\ldots,1}_{a_n+1},0,0,\ldots,0)
    \end{equation*}
    for each $i\in [m]$. Additionally, let
    \begin{equation*}
        \mathbf{b}_0=(0,0,\ldots,0),~
        \mathbf{b}_{i}=(\underbrace{1,1,\ldots,1}_{i(a_n+1)},0,0,\ldots,0)=\sum_{j=1}^i\mathbf{a}_j
    \end{equation*}
    for each $i \in [m]$. Let $Z \subset \mathbb{P}V_1 \times \cdots \times \mathbb{P}V_d$ be a minimal zero-dimensional scheme such that
    \begin{equation*}
        I_Z \subseteq \operatorname{Ann}(D_{a_1,\ldots,a_n}).
    \end{equation*}
    Consider the set 
    \begin{equation*}
        \bigcup_{z \in \operatorname{supp}(Z)}\{l \in \operatorname{Ann}(D_{a_1,\ldots,a_n})_{\mathbf{a}_i}~|~l(z)=0\}.
    \end{equation*}
    Since $|\operatorname{supp}(Z)|<\infty$, this cannot cover all of $\operatorname{Ann}(D_{a_1,\ldots,a_n})_{\mathbf{a}_i}$ by Lemma \ref{lemma:monomial, base point free}. For each $i \in [m]$, pick $l_i \in \operatorname{Ann}(D_{a_1,\ldots,a_n})_{\mathbf{a}_i}$ such that $l_i(z) \neq 0$ for all $z \in \operatorname{supp}(Z)$. Then each $l_i$ is not a zero-divisor on $A_{I_Z}$ by Lemma \ref{lemma:non-zero-divisor}. Hence, we have an exact sequence
    \begin{equation*}
        0 \rightarrow (A_{I_Z})_{\mathbf{b}_{i-1}}\xrightarrow{\cdot l_i} (A_{I_Z})_{\mathbf{b}_i} \rightarrow  (A_{I_Z+(l_i)})_{\mathbf{b}_i} \rightarrow 0,
    \end{equation*}
    and so the equality
    \begin{equation*}
        \operatorname{HF}(A_{I_Z+(l_i)};\mathbf{b}_i)=\operatorname{HF}(A_{I_Z};\mathbf{b}_i)-\operatorname{HF}(A_{I_Z};\mathbf{b}_{i-1}),
    \end{equation*}
    for each $i\in [m]$. Since $I_Z + (l_i) \subset \operatorname{Ann}(D_{a_1,\ldots,a_n})$, we have 
    \begin{equation*}
    \begin{aligned}
        &\operatorname{HF}(A_{I_Z+(l_i)};\mathbf{b}_i)\\
        &\geq \dim (A_{\operatorname{Ann}(D_{a_1,\ldots,a_n})})_{\mathbf{b}_i}\\
        &\geq |\{(\alpha_1,\ldots,\alpha_n) \in \mathbb{Z}_{\geq 0}^n~|~\alpha_1+\cdots+\alpha_n=i(a_n+1),~0 \leq \alpha_j \leq a_j~\text{for each}~j \in [n]\}|,
    \end{aligned}
    \end{equation*}
    for each $i \in [m]$, by Lemma \ref{lemma:monomial, rank of catalecticant}.
    Thus, we obtain
    \begin{equation*}
        \begin{aligned}
            &\mathbf{cR}(D_{a_1,\ldots,a_n}) \\
            & \geq \operatorname{HF}(A_{I_Z};\mathbf{b}_{m})\\
            &=\sum_{i=1}^{m} (\operatorname{HF}(A_{I_Z};\mathbf{b}_i)-\operatorname{HF}(A_{I_Z};\mathbf{b}_{i-1}))+\operatorname{HF}(A_{I_Z};\mathbf{0})\\
            &\geq \sum_{i=1}^{m} \operatorname{HF}(A_{I_Z+(l_i)};\mathbf{b}_i)+1\\
            &\geq \sum_{i=1}^m |\{(\alpha_1,\ldots,\alpha_n) \in \mathbb{Z}_{\geq 0}^n~|~\alpha_1+\cdots+\alpha_n=i(a_n+1),~0 \leq \alpha_j \leq a_j~\text{for each}~j \in [n]\}|+1\\
            &=|\{(\alpha_1,\ldots,\alpha_n) \in \mathbb{Z}_{\geq 0}^n~|~1 \leq i \leq m, \alpha_1+\cdots+\alpha_n=i(a_n+1),~0 \leq \alpha_j\leq a_j~\text{for each}~j \in [n]\}|+1\\
            &=|\{(\alpha_1,\ldots,\alpha_n) \in \mathbb{Z}_{\geq 0}^n~|~0 \leq i \leq m, \alpha_1+\cdots+\alpha_n=i(a_n+1),~0 \leq \alpha_j\leq a_j~\text{for each}~j \in [n]\}|\\
            &=\prod_{i=1}^{n-1}(a_i+1),
        \end{aligned}
    \end{equation*}
    where the last equality holds because if we select $\alpha_1,\ldots,\alpha_{n-1}$ freely but $0 \leq \alpha_j \leq a_j$ for all $j \in [n-1]$, then we can select $\alpha_n$ uniquely so that $\alpha_1+\cdots+\alpha_n$ is a multiple of $a_n+1$.
\end{proof}

\begin{remark}\label{remark:monomial with the same exponents}
    If $1 \leq a_1=\cdots =a_n:=a$, then Theorem \ref{theorem:cactus rank of monomial} and the Waring rank (\ref{eq:Waring rank of monomial}) imply that
    \begin{equation*}
        \mathbf{cR}(x_1^{a}\cdots x_n^{a})=\mathbf{R}(x_1^{a}\cdots x_n^{a})=(a+1)^{n-1}.
    \end{equation*}
    If $a=1$, then the monomial corresponds to the permanent tensor $\operatorname{perm}_n$, and hence we obtain
    \begin{equation*}
        \mathbf{cR}(\operatorname{perm}_n)=\mathbf{R}(\operatorname{perm}_n)=2^{n-1},
    \end{equation*}
    as described at Theorem \ref{theorem:main theorem}.(\romannumeral1).

    However, in general, we only have the bounds for the tensor rank of monomials as follow:
    \begin{equation*}   
        \prod_{i=1}^{n-1}(a_i+1) \leq \mathbf{R}(x_1^{a_1}\cdots x_n^{a_n})\leq \mathbf{R}_S(x_1^{a_1}\cdots x_n^{a_n})= \prod_{i=2}^n (a_i+1).
    \end{equation*}
    We leave the problem of determination of the tensor rank of monomials for future work.
\end{remark}

\section{Elementary Symmetric Polynomials}\label{section:Elementary Symmetric Polynomials}

Let $d,k,n \in \mathbb{Z}_{\geq 1}$ with $d \leq n$. We consider the elementary symmetric polynomial
\begin{equation*}
    \sigma_{d,n}=\sum_{1 \leq i_1<\cdots<i_d \leq n}x_{i_1}\cdots x_{i_d}.
\end{equation*}
Let $\{e_1,\ldots,e_n\}$ be the standard basis of $V:=\mathbb{C}^n$. We identify each variable $x_i$ to the vector $e_i$ for each $i \in [n]$. Then 
\begin{equation*}
    E_{d,n}:=\sum_{\substack{i_1,\ldots,i_d \in [n] \\ \text{pairwise distinct}}} e_{i_1}\otimes \cdots \otimes e_{i_d}
\end{equation*}
is the polarization of the elementary symmetric polynomial $\sigma_{d,n}$ up to nonzero scalar multiple. Consider this symmetric tensor as an element of $V_1 \otimes \cdots \otimes V_d$, where $V_1=\cdots=V_d=V$. Recall that
\begin{equation}\label{eq:inequalities for ranks of elementary symmetric polynomials}
    \mathbf{cR}(E_{d,n}) \leq \mathbf{R}(E_{d,n}) \leq \mathbf{R}_S(E_{d,n})=\mathbf{R}_S(\sigma_{d,n}).
\end{equation}
If we obtain a lower bound on $\mathbf{cR}(E_{d,n})$, it is also a lower bound on the others. Hence, we improve the lower bound for $\mathbf{cR}(E_{d,n})$ in Section \ref{subsection:improve lower bound on elementary symmetric polynomials}.

\subsection{Previous results}\label{subsection:previous results, elementary symmetric polynomials}

For a subset $I \subset [n]$ and an element $i \in [n]$, we define 
\begin{equation}\label{eq:sign function}
    \delta(I,i)=\begin{cases}
            1 &  \text{if}~i \notin I,\\
            -1 & \text{if}~i \in I.
    \end{cases}
\end{equation}
If $d=2k+1$ (odd), the Waring rank of $\sigma_{d,n}$ is 
\begin{equation*}
    \mathbf{R}_S(\sigma_{d,n})=\sum_{i=0}^{k} {n \choose i}.
\end{equation*}
by \cite[Theorem 3.4]{lee2016power}. First, the author showed that $\sigma_{d,n}$ has the Waring decomposition
\begin{equation}\label{eq:Lee's formula odd case}
    \sigma_{d,n}=\frac{1}{2^{d-1}\cdot d!}\sum_{I \subset [n], |I| \leq k} (-1)^{|I|} {n-k-|I|-1 \choose k-|I|} (\delta(I,1)x_1+\cdots+\delta(I,n)x_n)^d.
\end{equation}
Then the author improved the lower bound by using the classical apolarity theory and the following fact: for any nonzero $L \in S^1V^*$ and $I_Z \subset S(V^*)$ for a finite set of points $Z$, the linear form $L$ is not a zero-divisor in $S(V^*)/(I:(L))$. 

In the same paper, it was proved that the Waring rank of $\sigma_{d,n}$ for $d=2k$ (even) satisfies
\begin{equation*}
    \sum_{i=0}^{k} {n \choose i}-{n-1 \choose k}\leq \mathbf{R}_S(\sigma_{d,n})\leq \sum_{i=0}^{k} {n \choose i}.
\end{equation*}
The upper bound is from the Waring decomposition
\begin{equation}\label{eq:Waring rank of elementary symmetric polynomial by lee}
    \sigma_{d,n}=\frac{1}{2^{d}(n-d)\cdot d!}\sum_{I \subset [n], |I| \leq k} (-1)^{|I|} {n-k-|I|-1 \choose k-|I|} (n-2|I|)(\delta(I,1)x_1+\cdots+\delta(I,n)x_n)^d,
\end{equation}
and the lower bound is shown using an argument similar to that for odd $d$.

When improving the lower bounds, the author used the ranks of the catalecticant maps
\begin{equation*}
    C_r(\sigma_{d,n}):S^{r}V^* \rightarrow S^{d-r}V,~\Theta \mapsto \Theta \circ \sigma_{d,n}
\end{equation*}
for $r \in [d]$, which are described as in the following lemma.

\begin{lemma}[see {\cite[Lemma 3.2 and Corollary 3.3]{lee2016power}}]\label{lemma:rank of catalecticant map by lee}
   $\operatorname{rank}(C_r(\sigma_{d,n}))=\begin{cases}
            {n \choose r} & \text{if}~r \leq \lfloor d/2 \rfloor,\\
            {n \choose d-r} & \text{if}~r > \lfloor d/2 \rfloor.
        \end{cases}$
\end{lemma}

\subsection{Improved lower bounds}\label{subsection:improve lower bound on elementary symmetric polynomials}

In this section, we improve lower bound for $\mathbf{cR}(E_{d,n})$ following the framework described in Section \ref{subsubsection:framework} as in the previous sections. Then this also provides a lower bound for both $\mathbf{R}(E_{d,n})$ and $\mathbf{R}_S(\sigma_{d,n})$ by the inequalities (\ref{eq:inequalities for ranks of elementary symmetric polynomials}).

\begin{lemma}\label{lemma:elementary symmetric polynomial, rank of catalecticant} 
    For every $I \subset [d]$ with $|I|=r$, the dimension of $(A_{\operatorname{Ann}(E_{d,n})})_{\mathbf{1}_I}$ is
    \begin{equation}\label{eq:elementary symmetric polynomial, rank of catalecticant}
        \dim (A_{\operatorname{Ann}(E_{d,n})})_{\mathbf{1}_I}=\begin{cases}
            {n \choose r} & \text{if}~r \leq \lfloor d/2 \rfloor,\\
            {n \choose d-r} & \text{if}~r > \lfloor d/2 \rfloor.
        \end{cases}
    \end{equation}
\end{lemma}
\begin{proof}
    Let $I \subset [d]$ be a set with $|I|=r$. Since 
    \begin{equation*}
        \operatorname{Ann}(E_{d,n})_{\mathbf{1}_I}=\ker\left(C_I(E_{d,n}):\bigotimes_{i \in I} V_i^* \rightarrow \bigotimes_{j \in I^c}V_j,~\theta \rightarrow \theta \circ E_{d,n}\right),
    \end{equation*}
    we obtain
    \begin{equation*}
        \dim(A_{\operatorname{Ann}(E_{d,n})})_{\mathbf{1}_I}=\operatorname{rank}(C_I(E_{d,n})).
    \end{equation*}
    Consider a standard basis element $\bigotimes_{i \in I} e_{j_i}^*$ of $\bigotimes_{i \in I}V_i^*$. If $j_i=j_{i'}$ for some distinct $i,i' \in I$, then $\bigotimes_{i\in I}e_{j_i}^* \in \ker(C_I(E_{d,n}))$. Assume that $j_i$ are pairwise distinct, and let $E=\bigcup_{i \in I}\{j_i\}$. Then $|E|=|I|=r$. Since $E_{d,n}$ is symmetric, the result vector $(\bigotimes_{i \in I}e_{j_i}^*)(E_{d,n})$ depends only on the set $E$.  

    In addition, by the symmetry of $E
    _{d,n}$, the rows and columns of the matrix $C_I(E_{d,n})$ (with respect to the standard basis) indexed by permutations of the same indices are identical. If we retain only the rows and columns indexed by strictly increasing sequences of indices, we obtain precisely the same matrix representation of $C_r(\sigma_{d,n})$ with its zero rows and columns removed. Thus, by Lemma \ref{lemma:rank of catalecticant map by lee}, we obtain
    \begin{equation*}
        \operatorname{rank}(C_I(E_{d,n}))=\begin{cases}
            {n \choose r} & \text{if}~r \leq \lfloor d/2 \rfloor,\\
            {n \choose d-r} & \text{if}~r > \lfloor d/2 \rfloor.
        \end{cases}
    \end{equation*}
\end{proof}

\begin{lemma}\label{lemma:elementary symmetric polynomial, base point free} 
    Let $i,j \in [d]$ be distinct. Then $\operatorname{Ann}(E_{d,n})_{\mathbf{1}_{\{i,j\}}}$ is base-point-free.
\end{lemma}
\begin{proof}
    Consider the elements 
    \begin{equation*}
        e_a^* \otimes e_a^*,~e_b^* \otimes e_c^*-e_c^*\otimes e_b^* \in \operatorname{Ann}(E_{d,n})_{\mathbf{1}_{\{i,j\}}},~1 \leq a \leq n,~1 \leq b<c \leq n.
    \end{equation*}
    Suppose that, for nonzero vectors $\mathbf{v}=(v_1,\ldots,v_n)$ and $\mathbf{w}=(w_1,\ldots,w_n)$, all of the elements above vanish at the point $([\mathbf{v}],[\mathbf{w}]) \in \mathbb{P}(V_i) \times \mathbb{P}(V_j)$. Then $v_aw_a$ for all $a \in [n]$. In addition, $\mathbf{v}$ and $\mathbf{w}$ are linearly dependent, that is, $\mathbf{v}=\lambda \mathbf{w}$ for some $\lambda \neq 0$. Hence, $\lambda w_a^2=0$ for all $a \in [n]$. This is a contradiction.    
\end{proof}

\begin{theorem}\label{theorem:cactus rank of elementary symmetric polynomial}
    $\mathbf{cR}(E_{d,n}) \geq  \begin{cases}
            \sum_{i=0}^{k} {n \choose i} & \text{if}~d=2k+1,\\
            \sum_{i=0}^{k} {n \choose i} - {n-1 \choose k-1} & \text{if}~d=2k.
        \end{cases}$
\end{theorem}
\begin{proof}
    Let 
    \begin{equation*}
        \mathbf{a}_{i}=(0,\ldots,0,\underbrace{1}_{(2i-1)\text{-th}},\underbrace{1}_{(2i)\text{-th}},0,\ldots,0)
    \end{equation*}
    for each $i=1,2,\ldots,\lfloor d/2 \rfloor$, and let
    \begin{equation*}
        \mathbf{b}_0=(0,0,\ldots,0),~
        \mathbf{b}_{i}=(\underbrace{1,1,\ldots,1}_{2i},0,0,\ldots,0)=\sum_{j=1}^i\mathbf{a}_j
    \end{equation*}
    for each $i=1,\ldots,\lfloor d/2 \rfloor$. Let $Z \subset \mathbb{P}V_1 \times \cdots \mathbb{P}V_d$ be a zero-dimensional scheme such that
    \begin{equation*}
        I_Z \subseteq \operatorname{Ann}(E_{d,n}).
    \end{equation*}
    Consider the set 
    \begin{equation*}
        \bigcup_{z \in \operatorname{supp}(Z)}\{l \in \operatorname{Ann}(E_{d,n})_{\mathbf{a}_i}~|~l(z)=0\}.
    \end{equation*}
    Since $|\operatorname{supp}(Z)|<\infty$, this cannot cover all of $\operatorname{Ann}(E_{d,n})_{\mathbf{a}_i}$ by Lemma \ref{lemma:elementary symmetric polynomial, base point free}. For each $i=1,\ldots,\lfloor d/2 \rfloor$, pick $l_i \in \operatorname{Ann}(E_{d,n})_{\mathbf{a}_i}$ such that $l_i(z) \neq 0$ for all $z \in \operatorname{supp}(Z)$. Then each $l_i$ is not a zero-divisor on $A_{I_Z}$ by Lemma \ref{lemma:non-zero-divisor}. Hence, we have an exact sequence
    \begin{equation*}
        0 \rightarrow (A_{I_Z})_{\mathbf{b}_{i-1}}\xrightarrow{\cdot l_i} (A_{I_Z})_{\mathbf{b}_i} \rightarrow  (A_{I_Z+(l_i)})_{\mathbf{b}_i} \rightarrow 0,
    \end{equation*}
    and so the equality
    \begin{equation*}
        \operatorname{HF}(A_{I_Z+(l_i)};\mathbf{b}_i)=\operatorname{HF}(A_{I_Z};\mathbf{b}_i)-\operatorname{HF}(A_{I_Z};\mathbf{b}_{i-1}),
    \end{equation*}
    for each $i = 1,\ldots,\lfloor d/2 \rfloor$. Let $N_r$ denote $\dim(A_{\operatorname{Ann}(E_{d,n})})_{\mathbf{1}_I}$ in Lemma \ref{lemma:elementary symmetric polynomial, rank of catalecticant} (where $|I|=r$). Since $I_Z + (l_i) \subset \operatorname{Ann}(E_{d,n})$, we have 
    \begin{equation*}
        \operatorname{HF}(A_{I_Z+(l_i)};\mathbf{b}_i) \geq \dim (A_{\operatorname{Ann}(E_{d,n})})_{\mathbf{b}_i} = N_{2i}
    \end{equation*}
    for each $i = 1,\ldots,\lfloor d/2 \rfloor$, by Lemma \ref{lemma:elementary symmetric polynomial, rank of catalecticant}. Thus, we obtain
    \begin{equation*}
        \begin{aligned}
            \mathbf{cR}(E_{d,n}) & \geq \operatorname{HF}(A_{I_Z};\mathbf{b}_{\lfloor d/2 \rfloor})\\
            &=\sum_{i=1}^{\lfloor d/2 \rfloor} (\operatorname{HF}(A_{I_Z};\mathbf{b}_i)-\operatorname{HF}(A_{I_Z};\mathbf{b}_{i-1}))+\operatorname{HF}(A_{I_Z};\mathbf{0})\\
            &\geq \sum_{i=1}^{\lfloor d/2 \rfloor} \operatorname{HF}(A_{I_Z+(l_i)};\mathbf{b}_i)+1\\
            &\geq \sum_{i=0}^{\lfloor d/2 \rfloor} N_{2i}\\
            &=\sum_{\substack{0 \leq r \leq d\\ r\text{ is even}}}N_r\\
            &=:N_{\text{even}}.
        \end{aligned}
    \end{equation*}
    
    Similarly, if we use
    \begin{equation*}
        \mathbf{a}_{i}'=(0,\ldots,0,\underbrace{1}_{(2i)\text{-th}},\underbrace{1}_{(2i+1)\text{-th}},0,\ldots,0)
    \end{equation*}
    and 
    \begin{equation*}
        \mathbf{b}_0'=(1,0,\ldots,0),~
        \mathbf{b}_{i}'=(\underbrace{1,1,\ldots,1}_{2i+1},0,0,\ldots,0)=\mathbf{b}_0'+\sum_{j=1}^i\mathbf{a}_j'
    \end{equation*}
    instead of $\mathbf{a_i}$ and $\mathbf{b_i}$, then we obtain
    \begin{equation*}
        \mathbf{cR}(E_{d,n}) \geq \sum_{\substack{0 \leq r \leq d\\ r\text{ is odd}}}N_r=:N_{\text{odd}}.
    \end{equation*}
    Thus, we have 
    \begin{equation*}
        \mathbf{cR}(E_{d,n}) \geq  \max\left\{N_{\text{even}}, N_{\text{odd}}\right\}=\frac{1}{2}\left(N_{\text{even}}+N_{\text{odd}}+\left|N_{\text{even}}- N_{\text{odd}}\right|\right).
    \end{equation*}
    
    If $d=2k+1$, then $N_{\text{even}}=N_{\text{odd}}=\sum_{i=0}^k {n \choose i}$, and hence
    \begin{equation*}
        \mathbf{cR}(E_{d,n})\geq \sum_{i=0}^k {n \choose i}.
    \end{equation*}
    Now, we assume that $d=2k$. Then we obtain
    \begin{equation*}
        N_{\text{even}}+N_{\text{odd}}=2\sum_{i=0}^{k-1} {n \choose i} + {n \choose k}
    \end{equation*}
    and 
    \begin{equation*}
    \begin{aligned}
        N_{\text{even}}-N_{\text{odd}}&=2\sum_{i=0}^{k-1} (-1)^i{n \choose i} + (-1)^k{n \choose k}\\
        &=2(-1)^{k-1}{n-1 \choose k-1}+ (-1)^k{n \choose k}\\
        &=(-1)^k\left({n \choose k}-2{n-1 \choose k-1}\right).
    \end{aligned}
    \end{equation*}
    Here, we have
    \begin{equation*}
        {n \choose k}-2{n-1 \choose k-1}={n \choose k}-2\cdot \frac{k}{n}{n \choose k}=\left(1-2\cdot \frac{k}{n}\right){n \choose k} \geq 0,
    \end{equation*}
    because $n \geq d= 2k$. Hence, we obtain
    \begin{equation*}
        \mathbf{cR}(E_{d,n}) \geq \frac{1}{2}\left( \left(2\sum_{i=0}^{k-1} {n \choose i} + {n \choose k}\right)+\left({n \choose k}-2{n-1 \choose k-1}\right)\right)=\sum_{i=0}^k{n \choose i}-{n-1 \choose k-1}.
    \end{equation*}
\end{proof}

\begin{remark} \label{remark:lower bound of waring rank}
    Theorem \ref{theorem:cactus rank of elementary symmetric polynomial} gives the lower bound of the (cactus) Waring rank of the elementary symmetric polynomial as follows:
    \begin{equation*}
        \mathbf{R}_S(\sigma_{d,n}) \geq \mathbf{cR}_S(\sigma_{d,n}) \geq \mathbf{cR}(E_{d,n}) \geq  \begin{cases}
            \sum_{i=0}^{k} {n \choose i} & \text{if}~d=2k+1,\\
            \sum_{i=0}^{k} {n \choose i} - {n-1 \choose k-1} & \text{if}~d=2k.
        \end{cases}
    \end{equation*}
    We emphasize that the same lower bound for the Waring rank can be obtained directly as follows. Considering 
    \begin{equation*}
        \left(\frac{\partial}{\partial x_i}\right)^2\quad\textrm{for}~ 1 \leq i \leq n,
    \end{equation*}
    we have that $\operatorname{Ann}(\sigma_{d,n})_2$ is base-point-free. Thus, combining this fact and Lemma \ref{lemma:rank of catalecticant map by lee}, we can obtain the lower bound for the Waring rank similarly as in the proof of Theorem \ref{theorem:cactus rank of elementary symmetric polynomial}. For example, if $d=2k+1$, then we obtain
    \begin{equation*}
        \begin{aligned}
            \mathbf{R}_S(\sigma_{2k+1,n}) & \geq \operatorname{HF}(A_{I_Z};2k+1) \geq \sum_{i=0}^k \operatorname{HF}(A_{\operatorname{Ann}(\sigma_{d,n})};2i+1)=\sum_{i=0}^k {n \choose i},
        \end{aligned}
    \end{equation*}
    which recovers the main result of \cite{lee2016power} (see Section \ref{subsection:previous results, elementary symmetric polynomials}).
\end{remark}

\subsection{Improved upper bounds}\label{subsection:Improved upper bounds}

\begin{figure}[h]
    \centering
    \includegraphics[width=0.7\linewidth]{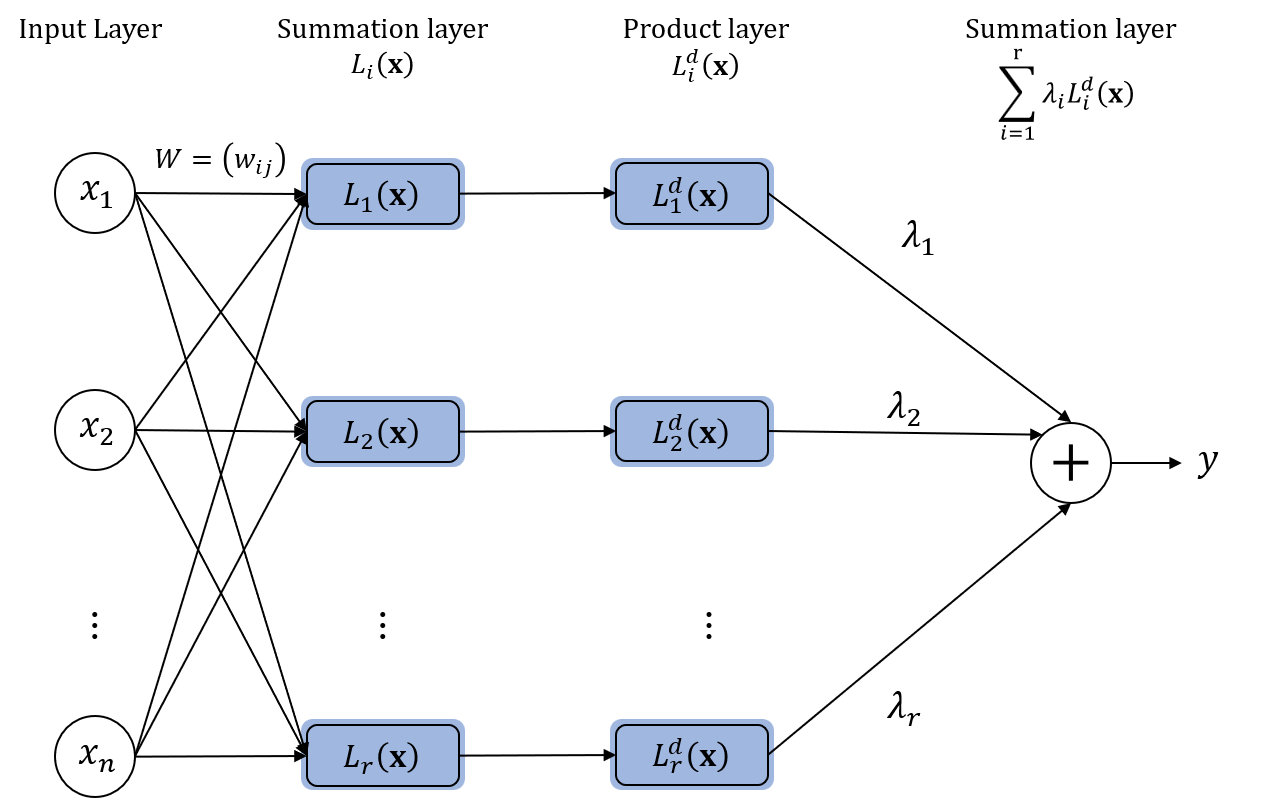}
    \caption{Architecture of the depth-three powering circuit ($\Sigma\Lambda^{d}\Sigma$) used to search for Waring decompositions of $\sigma_{d,n}$. The network computes $y=\sum_{i=1}^{r}\lambda_i L_i(\mathbf{x})^d$, where each $L_i$ is a linear form.}
    \label{fig:SPS_NN}
\end{figure}

A Waring decomposition can be represented by a depth-three powering circuit, also called a $\Sigma\Lambda^{d}\Sigma$ circuit, whose three computational layers form linear combinations of the inputs, take their $d$th powers, and compute a weighted sum of the resulting powers; see \cite{landsberg2017geometry}.
This circuit admits the neural network interpretation illustrated in Figure~\ref{fig:SPS_NN}.
Let $d\leq n$ be positive integers, and let $r$ be a number of summands. To avoid the additional implementation and optimization difficulties of training with complex-valued parameters, we conducted our numerical experiments using real-valued parameters. Any exact identity obtained with real linear forms and real coefficients remains valid over $\mathbb{C}$ and therefore yields an upper bound on the complex Waring rank.

Let $\mathbf{x}=(x_1,\ldots,x_n)^{\mathsf T}$, let $W=(w_{ij})\in\mathbb{R}^{r\times n}$ contain the coefficients of the linear forms, and let $\boldsymbol{\lambda}=(\lambda_1,\ldots,\lambda_r)^{\mathsf T}\in\mathbb{R}^r$.

The network represents the homogeneous polynomial
$$
F_{W,\boldsymbol{\lambda}}(\mathbf{x}) = \sum_{i=1}^{r}\lambda_i L_i(\mathbf{x})^d,
\qquad
L_i(\mathbf{x}) = \sum_{j=1}^{n}w_{ij}x_j.
$$
The inner product layer computes the linear forms $L_i(\mathbf{x})$, the tensor powering layer computes their $d$-th powers, and the output layer takes their weighted sum. 
No bias terms are included, so the output is homogeneous of degree $d$.
Since scalar coefficients can be absorbed into $d$-th powers over $\mathbb{C}$, an exact representation with width $r$ yields $\mathbf{R}_S(\sigma_{d,n})\leq r$. 

To search for a decomposition of $\sigma_{d,n}$, we compare the coefficients of the network output with those of the target polynomial.
Fix an ordering of all monomials of degree $d$ in $x_1,\ldots,x_n$. For the current weight matrix $W$, let $A\in\mathbb{R}^{\binom{n+d-1}{d}\times r}$ be the matrix whose $i$-th column is the coefficient vector of $L_i(\mathbf{x})^d$, and let $\mathbf{c}\in\mathbb{R}^{\binom{n+d-1}{d}}$ be the coefficient vector of $\sigma_{d,n}$ in the same ordering. 
Then the coefficient vector of the network output is $A\boldsymbol{\lambda}$, and we have the equivalence:
\[
F_{W,\boldsymbol{\lambda}}=\sigma_{d,n}
\quad\Longleftrightarrow\quad
A\boldsymbol{\lambda}=\mathbf{c}.
\]
We search for a Waring decomposition by minimizing the relative squared difference between the coefficients of $\sigma_{d,n}$ and those of $\sum_{i=1}^r\lambda_iL_i^d$:
\[
\mathcal{L}=\frac{\|A\boldsymbol{\lambda}-\mathbf{c}\|_2^2}{\|\mathbf{c}\|_2^2}.
\]
In the experiments on $\sigma_{4,5}$, we classified a run as numerically near-exact if its smallest relative coefficient residual $\sqrt{\mathcal{L}}$ was below $10^{-6}$.
For fixed linear forms $L_i$, this is a linear least-squares problem in $\boldsymbol{\lambda}$:
\[
\min_{\boldsymbol{\lambda}\in\mathbb{R}^r}\|A\boldsymbol{\lambda}-\mathbf{c}\|_2^2.
\]
We combine gradient-based optimization of the parameters with least-squares updates of $\boldsymbol{\lambda}$. In each least-squares step, the linear forms are held fixed. The matrix $A$ is recomputed when the linear forms change, and their contribution to the coefficient residual is taken into account when computing the gradient.


The number $r$ of nodes in each of the inner product and tensor power layers equals the number of power terms. 
We repeat the numerical search with different values of $r$ to seek low rank Waring decompositions. 

The numerical solutions suggest simple integer ratios among the coefficients of each linear form. 
We recover integer coefficients for the linear forms and rational values of $\lambda_i$, accounting for the change in scale. 
We then verify the identity by comparing all degree-four coefficients exactly over $\mathbb{Q}$. 
For $\sigma_{4,5}$, this yields the following $12$-term Waring decomposition:

\begin{equation} \label{eq:breakthrough}
\begin{aligned}
    \sigma_{4,5}&=\frac{1}{128}(x_1+x_2+x_3+x_4+2x_5)^4-\frac{1}{384}(x_1+x_2+x_3+x_4-2x_5)^4\\
    &-\frac{1}{192}(x_1+x_2+x_3-x_4+2x_5)^4-\frac{1}{192}(x_1+x_2-x_3+x_4+2x_5)^4\\
    &-\frac{1}{192}(x_1-x_2+x_3+x_4+2x_5)^4-\frac{1}{192}(-x_1+x_2+x_3+x_4+2x_5)^4\\
    &+\frac{1}{384}(x_1+x_2-x_3-x_4+2x_5)^4+\frac{1}{384}(x_1-x_2+x_3-x_4+2x_5)^4\\
    &+\frac{1}{384}(-x_1+x_2+x_3-x_4+2x_5)^4+\frac{1}{384}(x_1-x_2-x_3+x_4+2x_5)^4\\
    &+\frac{1}{384}(-x_1+x_2-x_3+x_4+2x_5)^4+\frac{1}{384}(-x_1-x_2+x_3+x_4+2x_5)^4.
\end{aligned}
\end{equation}
Direct expansion shows that the right-hand side has coefficient $1$ for each square-free monomial of degree $4$ and coefficient $0$ for every other monomial.
Hence, $\mathbf{R}_S(\sigma_{4,5}) \leq 12$.
The structure of this decomposition motivates the general formula.

\begin{theorem}\label{theorem:improved upper bound}
    For a subset $I \subset [n]$ and an element $i \in [n]$, let $\delta(I,i)$ be defined as in (\ref{eq:sign function}).
    If $d=2k$, then 
    \begin{equation}\label{eq:new Waring decomposition of elementary symmetric polynomial of even degree}
    \begin{aligned}
        \sigma_{d,n}=&\frac{1}{2^{d}\cdot d!}\sum_{I \in \mathcal{I}_k^{(1)}} (-1)^{|I|+1} {n-k-|I| \choose k-|I|} (\delta(I,1)x_1+\cdots+\delta(I,n-1)x_{n-1}-2x_n)^d\\
        &+\frac{1}{2^{d}\cdot d!}\sum_{I \in \mathcal{I}_k^{(2)}} (-1)^{|I|} {n-k-|I| \choose k-|I|} (\delta(I,1)x_1+\cdots+\delta(I,n-1)x_{n-1}+2x_n)^d,
    \end{aligned}
    \end{equation}
    where 
    \begin{equation*}
        \mathcal{I}_k^{(1)}=\{I \subset [n+1]~|~|I|\leq k~\text{and}~\{n,n+1\} \subset I\}
    \end{equation*}
    and 
    \begin{equation*}
        \mathcal{I}_k^{(2)}=\{I \subset [n+1]~|~|I|\leq k~\text{and}~\{n,n+1\} \subset I^c\}.
    \end{equation*}
    In particular, 
    \begin{equation*}
            \mathbf{R}_S(\sigma_{d,n}) \leq \sum_{i=0}^k {n-1 \choose i}+\sum_{i=0}^{k-2} {n-1 \choose i}= \sum_{i=0}^{k} {n \choose i} - {n-1 \choose k-1}.
        \end{equation*}
\end{theorem}
\begin{proof}
    Let $I \subset [n+1]$. For an element $i \in [n+1]$, we define a function $\delta(I,i)$ as in (\ref{eq:sign function}). By the Waring decomposition (\ref{eq:Lee's formula odd case}), we have
    \begin{equation*}
    \begin{aligned}
        &\sigma_{2k+1,n+1}\\
        &=\frac{1}{2^{2k}\cdot (2k+1)!}\sum_{I \subset [n+1], |I| \leq k} (-1)^{|I|} {n-k-|I| \choose k-|I|} (\delta(I,1)x_1+\cdots+\delta(I,n)x_n+\delta(I,n+1)x_{n+1})^{2k+1}.
    \end{aligned}  
    \end{equation*}
    If we apply $(\partial/\partial x_n+\partial/\partial x_{n+1})$ to the left-hand side of the equation above and evaluate $x_{n+1}=x_n$, then we obtain
    \begin{equation*}
        2 \cdot \sigma_{2k,n}.
    \end{equation*}
    If we do the same procedure to the right-hand side, then we obtain
    \begin{equation*}
    \begin{aligned}
        \frac{1}{2^{2k}\cdot (2k+1)!}\sum_{I \subset [n+1], |I| \leq k} &(-1)^{|I|} {n-k-|I| \choose k-|I|} (2k+1)(\delta(I,n)+\delta(I,n+1))\\
        &\cdot (\delta(I,1)x_1+\cdots+\delta(I,n-1)x_{n-1}+(\delta(I,n)+\delta(I,n+1))x_{n})^{2k}.
    \end{aligned}  
    \end{equation*}
    Since $I \in \mathcal{I}_k^{(1)} \cup \mathcal{I}_k^{(2)}$ if and only if $\delta(I,n)+\delta(I,n+1)\neq0$, the equation (\ref{eq:new Waring decomposition of elementary symmetric polynomial of even degree}) holds.
\end{proof}

Combining Theorems \ref{theorem:cactus rank of elementary symmetric polynomial} and \ref{theorem:improved upper bound} with the known result (\ref{eq:Lee's formula odd case}), we obtain the following corollary.

\begin{corollary}\label{corollary:cactus rank of elementary symmetric polynomial}
    $\mathbf{cR}(\sigma_{d,n})=\mathbf{cR}_S(\sigma_{d,n})=\mathbf{R}(\sigma_{d,n})=\mathbf{R}_S(\sigma_{d,n})=\begin{cases}
            \sum_{i=0}^k {n \choose i} & \text{if}~d=2k+1,\\
            \sum_{i=0}^k {n \choose i}-{n-1 \choose k-1} & \text{if}~d=2k.
        \end{cases}$
\end{corollary}

\begin{remark}
    When $n=d=2k+1$, then $\sum_{i=0}^k {n \choose i}=2^{2k}=2^{n-1}$. In addition, when $n=d=2k$, then $\sum_{i=0}^k{n \choose i}-{n-1 \choose k-1}=2^{2k-1}=2^{n-1}$. Hence, Corollary \ref{corollary:cactus rank of elementary symmetric polynomial} also implies 
    \begin{equation*}
        \mathbf{cR}(\operatorname{perm}_n)=\mathbf{R}(\operatorname{perm}_n)=2^{n-1},
    \end{equation*}
    as described at Theorem \ref{theorem:main theorem}.(\romannumeral1).
\end{remark}

\subsection{Identifiability} \label{subsection:Identifiability}
We begin with $d=2$ case $\sigma_{2, n}$. Quadratic forms have symmetric matrix representations and $\sigma_{2, n}$ is related to the adjacency matrix of the complete graph $K_n$. It is well known (e.g. from spectral graph theory) that this matrix has $-1$ as eigenvalue with multiplicity $n-1$. So, due to the orthogonal (or unitary over complex numbers) group action on this $(n-1)$-dimensional space, $\sigma_{2, n}$ is not identifiable for any $n\ge3$.

For $d=3$, the cubic case, the decomposition in \eqref{eq:Lee's formula odd case}
satisfies a symmetric version of Kruskal’s criterion if \(n\ge4\) (e.g. see \cite[Section 5.3]{MR3624400}) and is therefore the unique minimal Waring decomposition, up to the usual rescaling and reordering of summands. Thus, $\sigma_{3, n}$ is identifiable for any \(n\ge4\).


We next discuss the (non-)identifiability of $\sigma_{d,n}$ for a few more cases. Let \(Z\subset\mathbb P^{n-1}\) be the support of a minimal Waring decomposition of \(\sigma_{d,n}\). First, for \(d=4\) or \(d\ge5\) being odd, we claim that
\[
\operatorname{HF}(A_{I_Z};2)=\binom n2+1,
\quad \textrm{or equivalently}\quad
\dim(I_Z)_2=n-1.
\]

Taking second-order partial derivatives of the minimal Waring decomposition \(\sigma_{d,n}=\sum_{i=1}^r\lambda_i L_i^d\) from $Z$ yields, up to constant multiple, the following factorization of the second catalecticant \(C_2(\sigma_{d,n})\), as in the proof of
\cite[Theorem 3.13]{wang2023lower}:
\[
C_2(\sigma_{d,n}) \ = \ 
\begin{pmatrix}
| & & | \\
L_1^2 & \cdots & L_r^2 \\
| & & |
\end{pmatrix}
\begin{pmatrix}
\lambda_1 & & \\
& \ddots & \\
& & \lambda_r
\end{pmatrix}
\begin{pmatrix}
- & L_1^{d-2}& - \\
 & \vdots &  \\
- & L_r^{d-2} & -
\end{pmatrix} .
\]
For a linear form \(L=a_1x_1+\cdots+a_nx_n\in \mathbb{C}[x_1,\ldots,x_n]_1\), let
\(P_L=[a_1:\cdots:a_n]\) be the corresponding point.
For every form \(F\) of degree \(k\) in the dual ring $\mathbb{C}[y_1,\ldots,y_n]$,
we have \(F \circ L^k=0\) if and only if \(F(P_L)=0\).
Thus, the annihilator of
\(\langle L_1^k,\ldots,L_r^k\rangle\) is \((I_Z)_k\) and 
\begin{align*}
\dim \langle L_1^k, \dots, L_r^k \rangle \ = \ \dim \mathbb{C}[y_1,\ldots,y_n]_k - \dim (I_Z)_k \ = \operatorname{HF}(A_{I_Z}; k) .
\end{align*}
Since each \(\lambda_i\) is nonzero, Sylvester's rank inequality
applied to the above factorization gives
\[
\operatorname{HF}(A_{I_Z};2)+\operatorname{HF}(A_{I_Z};d-2)
\le |Z|+\operatorname{rank}( C_2(\sigma_{d,n}))
=|Z|+\binom n2.
\]

If \(d=4\), our rank formula gives \(|Z|=\binom n2+2\), so the above catalecticant inequality becomes
\[
2\operatorname{HF}(A_{I_Z};2)\le |Z|+\binom n2
=2\binom n2+2.
\]
If \(d=2k+1\ge5\), then
\[
\begin{aligned}
\operatorname{HF}(A_{I_Z};d-2)
&\ge
\sum_{i=0}^{k-1}
\operatorname{HF}(A_{\operatorname{Ann}(\sigma_{d,n})};\,2k-1-2i)\\
&=\sum_{i=1}^{k}\binom ni
=|Z|-1,
\end{aligned}
\]
where the inequality follows from Remark \ref{remark:lower bound of waring rank}, the first equality from Lemma \ref{lemma:rank of catalecticant map by lee}, and the last equality from
\(\mathbf{R}_S(\sigma_{2k+1,n})=\sum_{i=0}^{k}\binom ni\).
Consequently,
\[
\operatorname{HF}(A_{I_Z};2)\le |Z|+\binom n2-\operatorname{HF}(A_{I_Z};d-2)
\le\binom n2+1.
\]
Thus \(\operatorname{HF}(A_{I_Z};2)\le\binom n2+1\) in both cases.

On the other hand, the Hilbert-function inequality established in Remark \ref{remark:lower bound of waring rank} gives a lower bound
\[
\operatorname{HF}(A_{I_Z};2)\ge
\operatorname{HF}(A_{\operatorname{Ann}(\sigma_{d,n})};0)
+\operatorname{HF}(A_{\operatorname{Ann}(\sigma_{d,n})};2)
=1+\binom n2.
\]
Combining this with the upper bound proves the claimed equality, which is
\[
\dim(I_Z)_2
=\dim \mathbb{C}[y_1,\ldots,y_n]_2-\operatorname{HF}(A_{I_Z};2)
=\binom{n+1}{2}-\left(\binom n2+1\right)
=n-1.
\]
Now, since
\[
\operatorname{Ann}(\sigma_{d,n})_2=\langle y_1^2,\dots,y_n^2\rangle~,
\]
up to permuting the variables, we may assume that there exist nonzero \(a_1,\dots,a_{n-1}\in\mathbb C\) such that
\[
(I_Z)_2=
\langle y_1^2-a_1^2y_n^2,\dots,
y_{n-1}^2-a_{n-1}^2y_n^2\rangle.
\]
Consequently,
\[
Z\subseteq
\Gamma:=
\bigl\{[\varepsilon_1a_1:\cdots:\varepsilon_{n-1}a_{n-1}:1]
:\varepsilon_i\in\{\pm1\}\bigr\}.
\]
The parameters \(a_i\) may depend on the decomposition.
For the squarefree monomial $\sigma_{n,n}=x_1\cdots x_n$,
the stronger conclusion $Z=\Gamma$ follows from
Buczy\'nska--Buczy\'nski--Teitler's classification of
minimal Waring decompositions of monomials
\cite[Theorem 1]{MR3017012}.

Writing
\[
\sigma_{4,5}
=
\sum_{\boldsymbol{\varepsilon}\in\{\pm1\}^4}
c_{\boldsymbol{\varepsilon}}
\left(a_1\varepsilon_1x_1+\cdots+a_4\varepsilon_4x_4+x_5\right)^4,
\]
comparison of coefficients gives
\[
c_{\boldsymbol{\varepsilon}}
=
\frac{\varepsilon_1\varepsilon_2\varepsilon_3\varepsilon_4}
{384\,a_1a_2a_3a_4}
\left(1+\sum_{i=1}^4a_i\varepsilon_i\right).
\]
Since $|Z|=12$ and $|\Gamma|=16$, exactly four of all 16
coefficients $c_{\boldsymbol{\varepsilon}}$ vanish. Write
\[
\Gamma\setminus Z=\{p_1,p_2,p_3,p_4\},
\qquad
p_i=
[a_1\varepsilon_{i1}:a_2\varepsilon_{i2}:
 a_3\varepsilon_{i3}:a_4\varepsilon_{i4}:1],
\]
where $(\varepsilon_{i1},\dots,\varepsilon_{i4})
\in\{\pm1\}^4$.
The vanishing conditions, with all $a_i$ nonzero, are
\[
1+\sum_{i=1}^4a_i\varepsilon_{ij}=0,
\qquad (i=1,\ldots,4),
\]
or, equivalently,
\[
\begin{pmatrix}
\varepsilon_{11}&\varepsilon_{12}&\varepsilon_{13}&\varepsilon_{14}\\
\varepsilon_{21}&\varepsilon_{22}&\varepsilon_{23}&\varepsilon_{24}\\
\varepsilon_{31}&\varepsilon_{32}&\varepsilon_{33}&\varepsilon_{34}\\
\varepsilon_{41}&\varepsilon_{42}&\varepsilon_{43}&\varepsilon_{44}
\end{pmatrix}
\begin{pmatrix}
a_1\\a_2\\a_3\\a_4
\end{pmatrix}
=
\begin{pmatrix}
-1\\-1\\-1\\-1
\end{pmatrix}.
\]
By elementary linear algebra computations, one can verify that
$\sigma_{4,5}$ admits exactly five minimal Waring decompositions,
all of which are obtained from the decomposition described in
\eqref{eq:breakthrough} by permuting the coordinates.
The support of this decomposition is given by
\begin{align*}
Z&=\left\{
[\varepsilon_1:\cdots:\varepsilon_4:2]:
\varepsilon_i\in\{\pm1\},
|\{i:\varepsilon_i=-1\}|\in\{0,1,2,4\} 
\right\} .
\end{align*}
Further, we note that this non-identifiability of $f=\sigma_{4,5}$ makes it a \textit{singular} point of the corresponding secant variety $\sigma_{12}(v_4(\mathbb{P}^4))$ in $\mathbb{P}^{69}$, which can be shown by checking the dimension of $\mathbb{T}_{f}(\sigma_{12}(v_4(\mathbb{P}^4)))$, the embedded tangent space of $\sigma_{12}(v_4(\mathbb{P}^4))$ at $f$. If one estimates the dimension using the row span of the matrix in \cite[Section 2.3]{FH}, one can see that, from two different decompositions of $\sigma_{4,5}$ as above, the rank of the matrix is at least 60 which is greater than the expected value $59=\dim\sigma_{12}(v_4(\mathbb{P}^4))$.

For each $n=6,7$, however, the examples constructed below,
together with the previously described decomposition of $\sigma_{4,n}$, yield
at least two equivalence classes of minimal supports under coordinate permutations.
More precisely, we can construct additional minimal decompositions
by varying both the set of possible values of
$|\{i:\varepsilon_i=-1\}|$ and the projective tuple
$[a_1:\cdots:a_{n-1}:1]$.
For $\sigma_{4,6}$, we obtain two inequivalent minimal Waring
decompositions supported on the following sets:
\begin{align*}
Z&=\left\{
[\varepsilon_1:\cdots:\varepsilon_5:2]:
\varepsilon_i\in\{\pm1\},
|\{i:\varepsilon_i=-1\}|\in\{0,1,2,5\}
\right\}, \\
Z&=\left\{
[\varepsilon_1:\cdots:\varepsilon_5:1]:
\varepsilon_i\in\{\pm1\},
|\{i:\varepsilon_i=-1\}|\in\{0,1,3,5\}
\right\},
\end{align*}
where both sets have exactly $17$ points (note that $17={5\choose 0}+{5\choose1}+{5\choose2}+{5\choose5}=\mathbf{R}_S(\sigma_{4,6})$).

Similarly, $\sigma_{4,7}$ admits at least two inequivalent minimal
Waring decompositions with the following supports:
\begin{align*}
Z&=\left\{
[\varepsilon_1:\cdots:\varepsilon_6:2]:
\varepsilon_i\in\{\pm1\},
|\{i:\varepsilon_i=-1\}|\in\{0,1,2,6\}
\right\}, \\
Z&=\left\{
[3\varepsilon_1:\cdots:3\varepsilon_6:2]:
\varepsilon_i\in\{\pm1\},
|\{i:\varepsilon_i=-1\}|\in\{0,1,4,6\}
\right\}.
\end{align*}

Let us check one more case in $d=5$. We apply the same argument used for $\sigma_{4,5}$ to $\sigma_{5,6}$. 
Writing
\[
\sigma_{5,6}
=
\sum_{\boldsymbol{\varepsilon}\in\{\pm1\}^5}
c_{\boldsymbol{\varepsilon}} 
\left(a_1\varepsilon_1x_1+\cdots+a_4\varepsilon_4x_4+a_5\varepsilon_5x_5+x_6\right)^5,
\]
and comparing coefficients, we obtain
\[
c_{\boldsymbol{\varepsilon}} 
=
\frac{\varepsilon_1\varepsilon_2\varepsilon_3\varepsilon_4\varepsilon_5}
{3840\,a_1a_2a_3a_4a_5}
\left(1+\sum_{i=1}^5a_i\varepsilon_i\right).
\]
Solving the corresponding systems of linear equations in the
same manner as for $\sigma_{4,5}$, by direct computation we find that there exist a unique minimal support in this case which is given by
\[
Z=\left\{
[\varepsilon_1:\cdots:\varepsilon_5:1]:
\varepsilon_i\in\{\pm1\},
|\{i:\varepsilon_i=-1\}|\in\{0,1,2,4,5\}
\right\},
\]
where $Z$ has exactly $22$ points same as $\mathbf{R}_S(\sigma_{5,6})$. Recall that, in the case of $\sigma_{4,5}$, the tuple
$[1:1:1:1:2]$ gives rise to five distinct minimal supports
under coordinate permutations.
In the present case, however, all six coordinates of each point in $Z$ have the same magnitude $1$, and this $Z$ is invariant under all coordinate permutations.
Consequently, $\sigma_{5,6}$ is identifiable.

\section*{Code availability}
The code used to generate the results in Section~\ref{subsection:Improved upper bounds} is publicly available on GitHub at \url{https://github.com/taehyeong-matrix/Sigma_Pi_Sigma}.

\bibliographystyle{abbrvnat}
\bibliography{bibliography}

\end{document}